\let\ORIlabel\label
\let\ORIrefstepcounter\refstepcounter
\AddToHook{package/hyperref/before}{
  \let\label\ORIlabel
  \let\refstepcounter\ORIrefstepcounter
}

\documentclass[onefignum,onetabnum]{siamart190516}

\makeatletter
\renewcommand{\tableofcontents}{%
  \begingroup
    \parindent=0pt
    \parskip=0pt
    \noindent{\large\bfseries Contents}\par\medskip
    \@starttoc{toc}%
  \endgroup
}
\makeatother

\makeatletter
\def\l@section{\@dottedtocline{1}{0em}{2.3em}}
\def\l@subsection{\@dottedtocline{2}{1.5em}{3.2em}}
\def\l@subsubsection{\@dottedtocline{3}{3.8em}{4.1em}}
\makeatother

\usepackage{mathtools}
\usepackage{amssymb}
\usepackage{bm}
\usepackage{physics}
\usepackage{microtype}
\usepackage{algorithm}
\usepackage{algpseudocode}
\usepackage{booktabs}
\usepackage{graphicx}
\usepackage{multirow}
\usepackage{epstopdf}
\usepackage{subfigure}
\usepackage{tikz}
\usepackage{url}
\usepackage{color}
\usepackage[table]{xcolor}

\usepackage{rotating}
\usepackage{afterpage}
\usepackage{float}
\usepackage{array}

\newtheorem{example}{Example}

\headers{Tipping Theory}{Hao Wang, et al.}
\title{A unified mathematical framework for tipping}
\author{Hao Wang, Jacob Serpico, Shohel Ahmed, Tao Feng,\and Shan Gao\thanks{All authors are with the Interdisciplinary Lab for Mathematical Ecology \& Epidemiology (ILMEE), Department of Mathematical and Statistical Sciences, University of Alberta, Edmonton, AB T6G 2N8, Canada (ILMEE director: \email{hao8@ualberta.ca}; Corresponding author: \email{sgao9@ualberta.ca}).}}

\begin{document}

\maketitle

\begin{abstract}
Abrupt regime shifts, often called tipping points or critical transitions, occur across physical, biological, and engineered dynamical systems, yet the mathematical theory used to define and analyze them remains fragmented across subdisciplines. Conflating distinct dynamical mechanisms obscures both risk assessment and the design of reliable diagnostics. This review bridges these gaps by establishing a unified framework for the five principal drivers of critical transitions: bifurcation, rate, noise, phase, and frequency. We integrate tools from dynamical systems, including normal forms, perturbation theory, and large deviation theory, to emphasize that tipping risk is governed not only by local linear stability but by basin geometry, transient pathways, and forcing time scales, which also determine when classical early warning signals are expected to fail, particularly in high-dimensional or rate-dependent systems, and address the diagnostic challenge of distinguishing genuine stable states from ``long transients” (e.g., ghost attractors) that mimic stability. We propose complementary machine learning strategies to resolve these ambiguities. Through selected case studies, we illustrate the practical implications of basin geometry and transient mimicry. We conclude with open mathematical and computational problems, providing applied mathematicians and domain researchers with a coherent foundation for linking observed transitions to their underlying mechanisms.
\end{abstract}



\clearpage
\tableofcontents
\clearpage

\section{Introduction}
\label{sec:intro}
Why do ecosystems sometimes shift abruptly despite only gradual environmental change? This question lies at the centre of ecological studies. Ecosystems, like many complex dynamical systems, can remain apparently stable over long time horizons and then rapidly reorganize into another stable state in response to only a small additional perturbation~\cite{petraitis2013multiple}. 

\begin{figure}[ht]
    \centering
    \includegraphics[width=\linewidth]{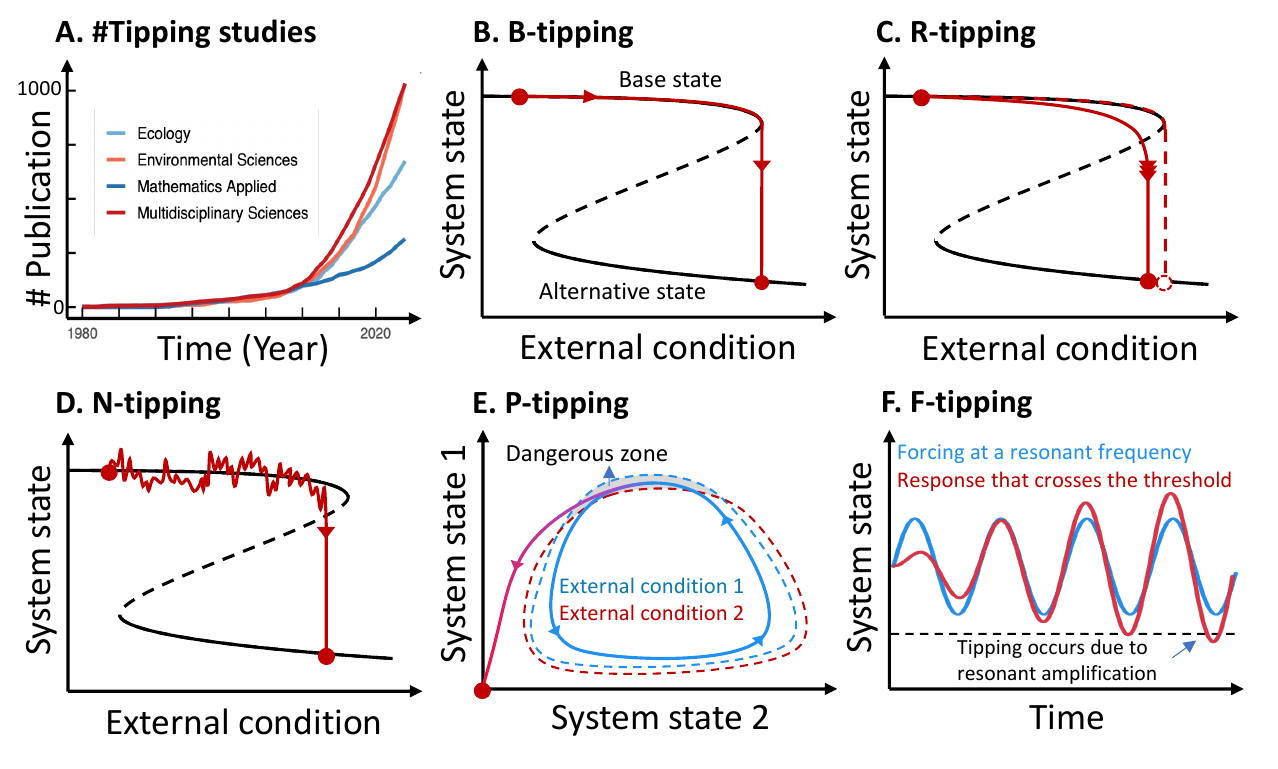}
    \caption{
        Accumulated counts of tipping points in the scientific literature across disciplines, and schematic illustrations of five tipping mechanisms. 
        (A) Cumulative number of publications in each category, showing their own tipping-like acceleration. Data collected from the \emph{Web of Science}.
        (B) Bifurcation-induced tipping. 
        (C) Rate-induced tipping. 
        (D) Noise-induced tipping. 
        (E) Phase-induced tipping.
        (F) Frequency-induced tipping.
        Panels (B-D) show schematic one-parameter bifurcation diagrams, with system state plotted against an external condition; in each case, the red trajectory illustrates how a system starting near the base state is carried across the tipping point into an alternative stable state. Panel (E) shows a phase portrait, where the red and blue contours show the boundary of the basin of attraction under the corresponding external condition. Panel (F) illustrates that periodic environmental forcing drives a critical transition through resonant amplification.
    }
    \label{fig:Accumulated_Publications_Tipping_Mechanism}
\end{figure}

Such behaviour is commonly described as \emph{tipping}, also referred to as a \emph{critical transition} or a \emph{catastrophic shift}~\cite{scheffer2001catastrophic}, which provides a mathematical framework for understanding how gradual or seemingly minor changes can produce abrupt qualitative shifts in system dynamics~\cite{gladwell2006tipping}. Tipping phenomena arise across systems that can differ greatly in scale, structure, and underlying mechanism, yet share a common phenomenology: nearby environmental or dynamical conditions can lead to radically different outcomes. For instance, shallow lakes can suddenly transition from a clear-water state to a turbid, algae-dominated state~\cite{dakos2008slowing}; neural networks can shift from quiescence to seizure~\cite{ashwin2012tipping}; small structural changes in microbial cross-feeding networks can trigger cascading losses of metabolites and consumers, resulting in abrupt, community-wide declines in diversity~\cite{clegg2025cross}; and the global climate can undergo rapid reorganization~\cite{lenton2008tipping}. The ubiquity of such phenomena makes tipping a central concept in ecology, environmental sciences, applied mathematics, and other fields concerned with abrupt change (see Figure~\ref{fig:Accumulated_Publications_Tipping_Mechanism}(A)).

Despite this shared phenomenology of abrupt transitions, the mechanisms underlying tipping events can differ greatly. The term ``tipping point" has instead become an umbrella for several mathematically distinct routes to critical transition. In some settings, it refers to the loss of stability of an equilibrium or periodic orbit under gradual parameter drift~\cite{roopnarine2008}; in others it refers to escape from a basin of attraction caused by noise, to failure of a system to track a rapidly moving attractor, or to transitions that depend critically on the phase or frequency of forcing~\cite{scheffer2009critical}. Mechanistic distinction matters because the mechanism determines the threshold, which mathematical tools are appropriate, what early-warning signals can reasonably be expected, and which interventions may prevent or reverse the transition~\cite{ashwin2012tipping,berglund2006noise,scheffer2009critical}. 

Recent efforts have sought to resolve this conceptual ambiguity by identifying three essential properties of tipping dynamics: self-reinforcing feedbacks that amplify change, threshold behaviour, and persistence that makes transition difficult to reverse~\cite{abrams2026integrating}. Transitions in which one or more of these properties are weak or absent may still be important, but are not necessarily considered as tipping points in the strict sense. While this conceptual synthesis provides an important basis for distinguishing tipping from more general nonlinear change, we focus on the mathematical meaning of the \emph{threshold} itself and on the dynamical mechanism by which that threshold is crossed.

This viewpoint leads to a broader interpretation of the word ``threshold", not only as a critical parameter value on a bifurcation diagram. We then organize tipping mechanisms according to the origin of the threshold and the route by which the trajectory crosses it. Five mechanisms that feature prominently in the current literature can be distinguished, together with schematic illustrations provided in Figure~\ref{fig:Accumulated_Publications_Tipping_Mechanism} (B-F):
\begin{itemize}
    \item \emph{Bifurcation-induced tipping (B-tipping)} occurs when a parameter change causes a qualitative change in the system’s invariant sets, typically by creating or destroying an attractor via a bifurcation \cite{ashwin2012tipping}. Classic examples include a saddle-node bifurcation, which eliminates a stable equilibrium, as seen in the collapse of lake water clarity when nutrient levels exceed a critical load \cite{Gilarranz2022}. 
    \item \emph{Rate-induced tipping (R-tipping)} arises in nonautonomous systems when external conditions change too quickly for the state to track the moving equilibrium that would otherwise still be stable \cite{panahi2023}. For instance, if atmospheric CO$_2$ or freshwater input into the North Atlantic increases rapidly, the Atlantic Meridional Overturning Circulation (AMOC) can collapse due to transient overshoot, even if a slow change to the same final conditions would have preserved it \cite{ritchie2023}. 
    \item \emph{Noise-induced tipping (N-tipping)} refers to transitions where stochastic fluctuations drive the system out of the basin of attraction of a stable state, and the trajectory remains outside that basin and is attracted to an alternative stable state~\cite{berglund2006noise}. N-tipping can occur without crossing the bifurcation threshold. One such example is an ecological population that, due to a prolonged period of unfavourable years or extreme events, goes extinct despite environmental conditions remaining, on average, conducive to persistence~\cite{meng2020, ashwin2012tipping}. 
    \item \emph{Phase tipping (P-tipping)} occurs when a rapid change in an external force pushes the system across a basin boundary only from certain phases of the oscillation. P-tipping arises from the geometry of the basins of attraction, while the cycle's stability is maintained. Some parts of the cycle or its neighbourhood are vulnerable while others remain basin-stable~\cite{alkhayuon2021phase}. For example, predator-prey coexistence can shift to extinction when climatic disturbance occurs at a certain phase, although the magnitude of the change does not necessarily drive the shift~\cite{alkhayuon2023stochastic}.
    \item \emph{Frequency-induced tipping (F-tipping)} is a recently recognized mechanism wherein periodic environmental forcing drives a critical transition through resonant amplification~\cite{gao2026frequency}. F-tipping occurs when subthreshold perturbations at the appropriate frequency destabilize an equilibrium. Because natural periodic forcing is inherently coupled with noise, interpreting ecological tipping without accounting for stochasticity remains challenging. Examples of such resonance-driven dynamics include tipping resonance in glacial cycles~\cite{courtney2026resonance} and stochastic resonance in the outbreaks of infectious diseases and pest species~\cite{blarer1999resonance}.
\end{itemize}
Although these five mechanisms describe distinct routes to tipping, their mathematical formulations have largely developed in parallel. Specifically, different mechanisms are often introduced under different dynamical settings, assumptions, and notation, making their mathematical relationships less transparent~\cite{hastings2026tipping}. This fragmentation creates several difficulties: it obscures which features of tipping are shared across mechanisms and which are mechanism-specific; it makes direct comparison of analytical methods and early-warning indicators difficult; and it complicates the study of situations in which several mechanisms act simultaneously. More fundamentally, without a common formulation, the distinction among tipping mechanisms is often expressed through intuitive, mechanism-specific descriptions rather than through systematic identification of the dynamical component that generates the threshold and the process that drives its crossing~\cite{van2016you}. A unified mathematical framework is therefore needed not to erase distinctions among tipping mechanisms, but to make them precise within a common dynamical language.

This review is motivated by that challenge. This article aims to unify the mathematical frameworks for these different tipping mechanisms and bridge recent theoretical advances with practical applications. We provide formal mathematical definitions of B-, R-, N-, P-, and F-tipping in autonomous, non-autonomous, and stochastic dynamical systems. We summarize canonical models and normal forms that exemplify each tipping type, and we discuss the analytical and computational tools (bifurcation analysis, geometric singular perturbation theory, large-deviation methods, and early-warning statistics) used to study them. We also compare inference approaches and highlight challenges in diagnosing tipping points from finite, noisy time series. Finally, we survey a range of case studies spanning lake ecosystems, behavioural ecology, and physical acoustics to illustrate how these tipping mechanisms manifest in real-world scenarios. In the following sections, we examine selected applications in detail, each showcasing different tipping phenomena, and we consider potential strategies for anticipating or preventing undesirable critical transitions.

\section{A unified mathematical framework of tipping mechanisms}
\label{sec:general_formulation}

Our central premise is that the apparently different tipping mechanisms can be embedded within a common mathematical structure. Let $x(t) \in \mathbb{R}^n$ denote the system state. We consider
\begin{equation} \label{eq:master_equation}
    dx(t) = f(x(t),\mu(t))dt + \sqrt{2\epsilon}\,\sigma(x(t))\,dW(t),
\end{equation}
where 
$f: \mathbb{R}^n \times \mathbb{R}^p \to \mathbb{R}^n$ represents the intrinsic vector field dependent on time-varying parameters $\mu(t)$, and ${W}_t$ is an $m$-dimensional Wiener process. The parameter $\epsilon\geq0$ scales the overall noise intensity, and $\sigma: \mathbb{R}^n \to \mathbb{R}^{n\times m}$ denotes the diffusion coefficient.

Equation~\eqref{eq:master_equation} provides a common mathematical setting for directly comparing the five tipping mechanisms. Each mechanism corresponds to certain reductions of this equation and to the quantities that control the transition, as summarized in Table~\ref{tab:tipping_mechanism_scenarios}. Hence, what differs among tipping mechanisms is therefore not the basic notion of transition, but which mathematical object creates the relevant threshold and what drives the system across it.

\begin{table}
\caption{Scenarios in which different tipping mechanisms arise as reductions or dominant regimes of the unified system~\eqref{eq:master_equation}.}
\label{tab:tipping_mechanism_scenarios}
\centering
\small
\begin{tabular}{lp{5.0cm}p{4.9cm}}
\toprule
\textbf{Mechanism} & \textbf{Scenario in system~\eqref{eq:master_equation}} & \textbf{Triggering condition} \\
\midrule

B-tipping 
& $\epsilon=0$, and $\mu=\mu(t)$ acts as a static control parameter over time.
&The parameter $\mu$ crosses a critical value $\mu_c$.\\

\hspace{1em}\\

R-tipping 
& $\epsilon=0$, and $\mu=\mu(t)$ acts as a control parameter varies at a finite rate.
& The rate of parameter change makes the system fail to track a moving attracting state.\\

\hspace{1em}\\

N-tipping 
& $\epsilon>0$, while the deterministic attracting state remains present and locally stable.
& Random fluctuations, controlled by $\epsilon$ and $\sigma(x)\sigma(x)^\top$ such that the system is pushed to a new basin of attraction.\\

\hspace{1em}\\

P-tipping 
& $\epsilon=0$, and the same abrupt change in $\mu(t)$ occurs at different phases of an attracting limit cycle.
& At some phases, the state lies inside the basin of the corresponding cycle after the shift. At others, it lies outside the closure of that basin.\\

\hspace{1em}\\

F-tipping 
& $\epsilon=0$, and $\mu(t)=\mu_0+A\sin(2\pi t/T)$, where $A,T>0$.
& The forcing frequency $\omega=\frac{1}{T}$ is close to the intrinsic frequency such that the resonance occurs.\\

\bottomrule
\end{tabular}
\end{table}

\subsection{Bifurcation-induced tipping}
\label{sec:B}
Dynamical systems, across diverse domains and scales, can exhibit multiple stable states and transition between them \cite{scheffer2001catastrophic,strogatz2018nonlinear}. A central theme in the study of such transitions is how systems respond to gradual changes in internal or external conditions, particularly when small parameter variations produce abrupt qualitative shifts. These threshold-like responses can lead to regime shifts, in which the system moves from one dynamical state to another in a way that may be difficult, costly, or even impossible to reverse \cite{scheffer2009critical,dakos2024tipping}. 
 
Bifurcation theory provides the classical mathematical framework for describing this mechanism. In particular, a transition can occur when a control parameter reaches a critical value at which an equilibrium either disappears or becomes unstable. When such a bifurcation destroys or destabilizes the attracting regime followed by the system and thereby induces a transition away from that regime, the resulting phenomenon is referred to as \emph{bifurcation-induced tipping} (B-tipping)~\cite{ashwin2012tipping}. Bifurcations are widespread and governed by well-studied mathematical formulas; therefore, they provide a robust theoretical basis for identifying tipping points in original systems \cite{scheffer2009early}.

Bifurcation-induced tipping arises from the deterministic part of the unified system \eqref{eq:master_equation} when periodic forcing and stochastic fluctuations ($\epsilon$) are absent. When $\mu(t)$ varies sufficiently slowly, the evolving dynamics can be understood relative to the corresponding family of frozen autonomous systems
\begin{equation}\label{eq:frozen model}
    \dot{x} = f(x,\mu), \qquad x \in \mathbb{R}^n,\ \mu \in \mathbb{R}^p,
\end{equation}
obtained by holding $\mu$ fixed. 

\begin{definition}[Bifurcation-induced tipping]
Let $\mathcal{P}\subset\mathbb{R}^p$ be a continuous parameter path, and suppose that $\mathcal{A}(\mu)$ is a family of attracting invariant sets of the frozen system \eqref{eq:frozen model}, such as stable equilibria or stable periodic orbits, for parameter values $\mu\in \mathcal{P}$ before a critical value $\mu_c\in \mathcal{P}$. We say that the system undergoes bifurcation-induced tipping along the path $\mathcal{P}$ if, at $\mu=\mu_c$, the attracting set $\mathcal{A}(\mu)$ loses stability or ceases to exist through a bifurcation, thereby inducing a qualitative transition away from the original attracting regime.
\end{definition}

\subsubsection{Local bifurcations}
\begin{figure}[ht]
    \centering
    \includegraphics[width=\textwidth]{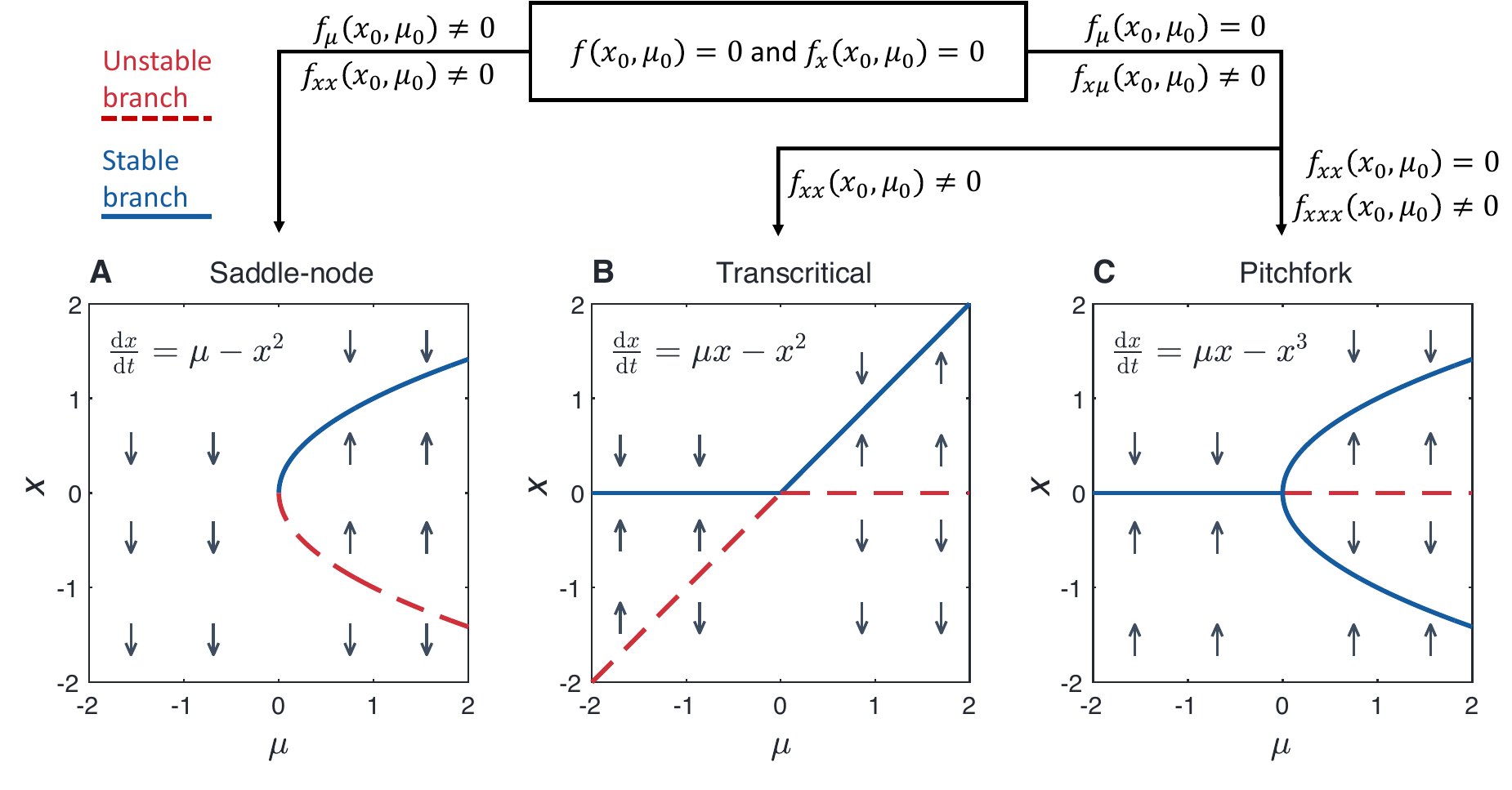}
    \caption{Illustration of the three local bifurcations in one-dimensional systems with stability structure and corresponding nondegeneracy conditions. Arrows indicate the direction of the vector field. The bifurcation conditions are expressed using partial derivatives of $f(x,\mu)$, where subscripts denote differentiation with respect to the corresponding variable.}
    \label{fig:b-tipping}
\end{figure}

A local bifurcation occurs when the qualitative behaviour of a dynamical system changes near an equilibrium point or near a periodic orbit as a parameter varies. For one-dimensional systems, if $\mathcal{A}(\mu)=x_0(\mu)$ is a branch of stable equilibria, it follows that $f(x_0(\mu),\mu)=0$. If $f_x(x_0,\mu)\neq0$, the local stability of an equilibrium is determined by the sign of $f_x(x_0,\mu) $, which reflects the strength and direction of restorative feedback, as shown in Figure \ref{fig:b-tipping}. Equivalently, the unique linearized eigenvalue can be written as $\lambda=f_x(x_0, \mu)$.

\begin{figure}[ht]
    \includegraphics[width=0.8\textwidth]{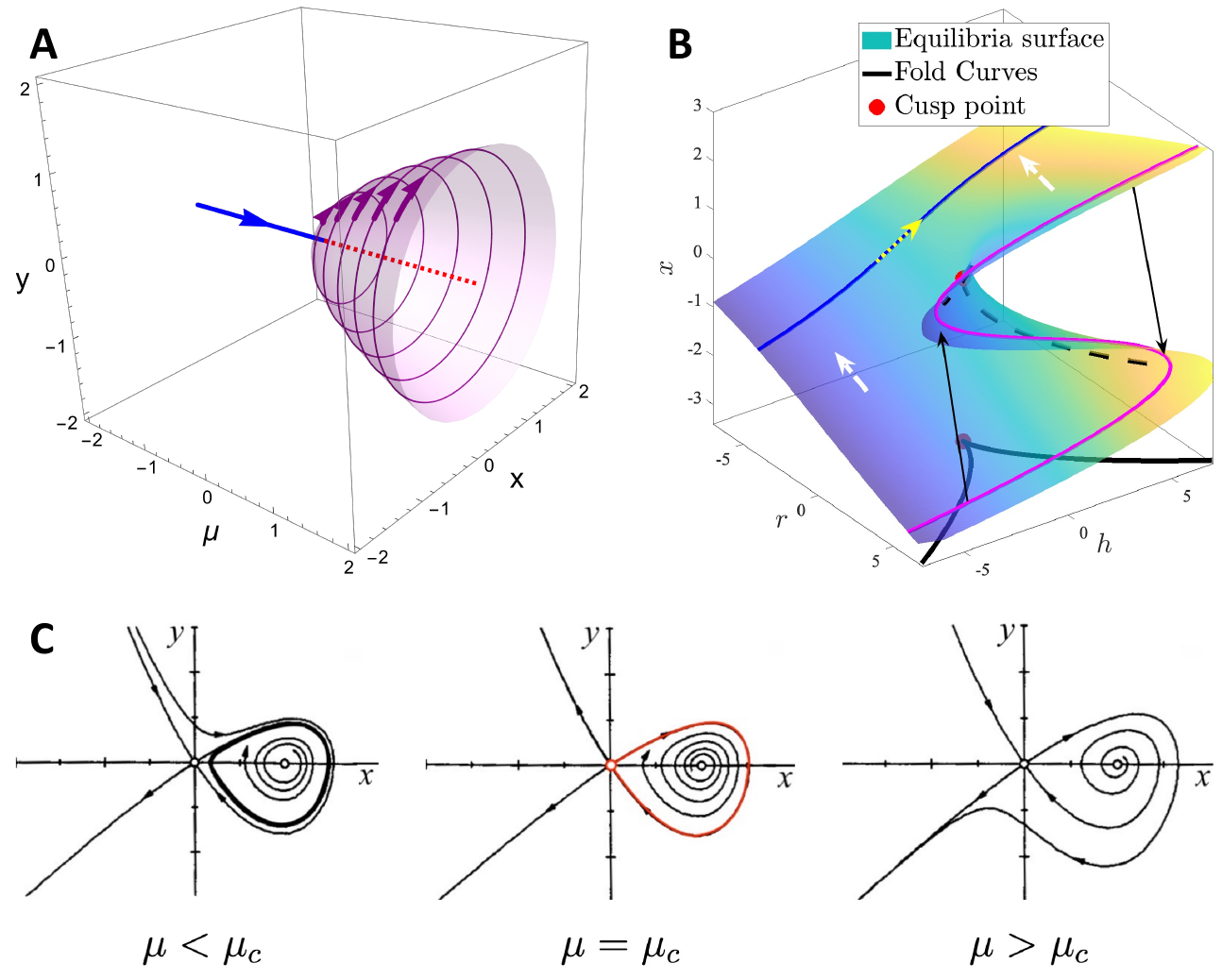}
    \caption{Bifurcation structures beyond the one-dimensional local cases. (A) Hopf bifurcation, in which an equilibrium changes stability through a complex-conjugate eigenvalue pair; (B) cusp bifurcation, a codimension-two bifurcation in dynamical systems where two lines of saddle-node bifurcations meet; and (C) homoclinic bifurcation, a global bifurcation involving the collision of a trajectory with a saddle equilibrium. Detailed models are presented in Appendix~\ref{Normal Forms}.}
    \label{fig:b-tipping2}
\end{figure}

A bifurcation occurs at $\mu=\mu_0$ if arbitrarily small changes in $\mu$ produce systems that are not topologically equivalent; thus the phase portrait changes qualitatively. Local bifurcations correspond to qualitative changes in the dynamics that occur when the local linearization about an equilibrium or periodic orbit is altered, typically signalled by eigenvalues reaching the imaginary axis for equilibria or nontrivial Floquet multipliers reaching the unit circle for periodic orbits. Under a slow variation of a parameter, a stable equilibrium or limit cycle may lose stability at a critical value $\mu_c$, prompting the system to tip into a different dynamical regime. Canonical examples include saddle-node, transcritical, pitchfork, and Hopf bifurcations (see Figures~\ref{fig:b-tipping} and~\ref{fig:b-tipping2}A). According to the centre manifold theorem, the dynamics of complex systems near a local bifurcation simplify to a lower-dimensional set of prototypical normal forms~\cite{strogatz2018nonlinear} (see the boxed equations in Figure~\ref{fig:b-tipping}), providing a strong basis for detecting tipping phenomena in real systems. As the control parameter $\mu$ is varied, the system may undergo a sequence of bifurcations, each associated with a characteristic normal form. For real-eigenvalue bifurcations, the leading eigenvalue $\nu$ approaches zero. For a Hopf bifurcation, a complex-conjugate pair of eigenvalues approaches the imaginary axis. In both cases, the local linear recovery rate of the equilibrium decreases as the stability threshold is approached, and nearby phase-space trajectories deform around the prevailing attractor. This deformation intensifies near the tipping point, which is reached when the relevant spectral stability condition is satisfied. In higher-dimensional settings, local stability is governed by the Jacobian $D_x f(x_0,\mu)$ evaluated at the equilibrium $x_0$. The equilibrium is locally asymptotically stable if all eigenvalues of $D_x f$ have negative real parts and unstable if any eigenvalue has a positive real part. If the largest real part is zero, linearization alone is generally inconclusive. For more details, see~\cite{Perko2013}.

In a saddle-node bifurcation, a stable equilibrium collides with a nearby unstable equilibrium, and the pair annihilates (see Figure \ref{fig:b-tipping}A). Beyond this point, trajectories eventually leave the neighbourhood of the disappeared equilibrium and may approach an alternative attractor. This mechanism is often invoked to explain critical transitions, such as lake eutrophication, where increasing nutrient loading can drive the system through a saddle-node bifurcation, inducing a rapid shift from a clear-water to a turbid-water state~\cite{scheffer2001catastrophic}. In climate dynamics, the collapse of the AMOC has likewise been associated with a saddle-node structure~\cite{lenton2008tipping}. 

In a transcritical bifurcation, two equilibrium branches intersect and exchange stability. As the parameter crosses the critical value, the previously attracting equilibrium loses stability, while the other branch becomes stable (see Figure~\ref{fig:b-tipping}B). This scenario arises naturally in epidemiological Susceptible-Infectious-Susceptible (SIS) models: the disease-free and endemic equilibria exchange stability when the transmission rate crosses the threshold corresponding to $\mathcal{R}_0=1$~\cite{anderson1991infectious}.

A pitchfork bifurcation arises when a symmetric equilibrium loses stability, and a pair of symmetry-broken equilibria emerges (supercritical case). Generic nearby trajectories approach one of the new stable branches (see Figure~\ref{fig:b-tipping}C). In effect, the dynamics select among alternative stable configurations once the bifurcation threshold is crossed. This symmetry-breaking mechanism is ubiquitous in pattern-forming systems in developmental biology, where homogeneous cell states split into differentiated fates as biochemical parameters vary \cite{tran2009bifurcation}.

A Hopf bifurcation, by contrast, occurs when a complex-conjugate pair of eigenvalues crosses the imaginary axis with nonzero speed as a parameter changes, destabilizing an equilibrium and giving rise to oscillations. In the simplest setting, a system undergoes a Hopf bifurcation at $(x_0,\mu_0)$ when the Jacobian $D_xf(x_0,\mu_0)$ has a simple pair of purely imaginary eigenvalues $$\lambda_{1,2}(\mu_0) = \pm i \omega_0, \quad \omega_0 > 0,$$ with all other eigenvalues having negative real parts, and this pair crosses the imaginary axis transversely as $\mu$ passes through $\mu_0$, that is,
\begin{equation*}
   \left.\dfrac{d}{d\mu} \operatorname{Re}\,\lambda_{1,2}(\mu)\right|_{\mu=\mu_0} \neq 0.  
\end{equation*}
For a nondegenerate Hopf bifurcation, the first Lyapunov coefficient satisfies $l_1(\mu_0)\neq0$~\cite{Perko2013}. Hopf tipping phenomena have been documented in predator-prey dynamics, where resource enrichment drives a transition from stable coexistence to sustained cycles (the paradox of enrichment)~\cite{Rosenzweig1963} and its reversal~\cite{ahmed2024stoichiometric}. Related Hopf mechanisms also appear in cardiac electrophysiology, where changes in ion-channel conductance can trigger pathological oscillations in cardiac tissue~\cite{karagueuzian2013bifurcation,kugler2016early}. 

Local bifurcations often admit early-warning indicators, including critical slowing down, increasing variance, and rising autocorrelation, because the relevant leading eigenvalue approaches its critical boundary as the tipping threshold is approached. Such approaches are most effective when local stability properties control the transition and when competing attractors remain well separated~\cite{carpenter2006rising,o2021early,dakos2024tipping,scheffer2015generic}.

\subsubsection{Global bifurcations}
Global bifurcations are qualitative changes in a dynamical system that arise from interactions between invariant sets and their stable and unstable manifolds across the entire phase space, rather than from local linearization near a single equilibrium. Unlike local bifurcations, which can often be diagnosed by monitoring eigenvalues of the Jacobian at a fixed point, global bifurcations may occur even when all equilibria retain their local stability because the global geometry of trajectories and manifold connections is reorganized. This distinction is crucial in the study of tipping phenomena: transitions can be triggered by a deformation of basins of attraction, the creation or destruction of separatrices, or the opening of new ``escape routes'', allowing trajectories to leave one attractor and reach another without any local loss of stability. A detailed mathematical treatment of these bifurcations is beyond the scope of this work (see~\cite{strogatz2018nonlinear} for a comprehensive discussion). Below, we highlight several global mechanisms that commonly arise in tipping-point scenarios.

A cusp bifurcation is a codimension-two organizing center at which two saddle-node (fold) bifurcation curves meet, giving rise to the archetypal folded equilibrium surface that structures hysteresis and multistability. Within the cusp region, several equilibria coexist (typically two stable branches separated by an unstable one), and small parameter variations can carry the system across a fold, precipitating a sudden loss of the current equilibrium and a rapid jump to an alternative state. Figure~\ref{fig:b-tipping2}B shows the associated geometry: the coloured surface depicts equilibrium states, the black curves trace the fold lines, and the red marker identifies the cusp point where the folds meet. The arrows indicate typical trajectories approaching and departing the folds, emphasizing how slow parameter drift can induce discontinuous transitions between branches (the canonical catastrophe mechanism underlying path dependence). This mechanism is central in tipping studies: gradual forcing may move the system past a fold even when critical slowing down is difficult to detect, producing an abrupt regime shift and, upon parameter reversal, the characteristic hysteresis loop. Cusp bifurcations arise across many applied settings. In climate dynamics, transitions between glacial and interglacial states have been modelled via cusp catastrophes driven by ice-albedo and carbon-cycle feedbacks~\cite{sieber2012nonlinear}. In ecosystem ecology, bistability between vegetated and desert states in semi-arid landscapes can emerge from a cusp structure shaped by rainfall and grazing~\cite{rietkerk2004self}. In neuroscience, cusp and fold catastrophes capture switching between resting, spiking, and bursting regimes in conductance-based neuron models~\cite{chen2014cusp}. In engineering, cusp catastrophes explain bimodality and abrupt transitions in riverbank stability, where small parameter changes can sharply reduce the safety factor and trigger failure~\cite{sadeghfam2023mathematical}. Across these examples, the cusp bifurcation delineates the conditions under which tipping, hysteresis, and rapid state changes are expected.

A homoclinic bifurcation occurs when the unstable manifold of a saddle equilibrium reconnects with its stable manifold, creating a closed homoclinic loop (see Figure~\ref{fig:b-tipping2}C). When a stable periodic orbit is destroyed through a homoclinic bifurcation, the orbit approaches a homoclinic loop as the control parameter approaches $\mu_c$, and its period grows without bound. At $\mu=\mu_c$, the periodic orbit is replaced by a homoclinic loop attached to the saddle, while on the other side of $\mu_c$ this periodic orbit no longer exists. This global rearrangement of invariant manifolds abruptly terminates sustained oscillations and can generate long-lived transient dynamics. Homoclinic bifurcations are implicated in a wide range of applications. In neuroscience, the onset of repetitive firing in Type~I excitable neurons is often organized by saddle-node on invariant circle (SNIC) or homoclinic mechanisms, yielding sharp transitions between rest and spiking~\cite{izhikevich2000neural}. In ecology, homoclinic loops can underlie sudden shifts between small-amplitude cycles and outbreak oscillations in predator-prey and insect population models~\cite{hastings2001transient}. In climate science, conceptual models of thermohaline circulation and Dansgaard-Oeschger variability exhibit homoclinic structure associated with abrupt warming or cooling events~\cite{cimatoribus2013dansgaard}. In engineering, homoclinic trajectories arise in mechanically forced or damped nonlinear oscillators and can mark transitions between periodic and chaotic vibrations~\cite{guckenheimer2013nonlinear}. These examples emphasize how global geometric features of phase space can trigger sudden regime shifts.

In practice, many real-world systems form complex networks of interacting components, where feedback produces nonlinear dynamics and emergent, adaptive behaviour that cannot be understood by analyzing parts in isolation. In such settings, tipping points often coincide with bifurcations: slow, continuous changes in control parameters can destabilize the prevailing attractor and trigger an abrupt transition to an alternative stable state. Tipping cascades arise when a bifurcation in one subsystem perturbs the parameters or feedback structure of another, thereby reducing its resilience and bringing it closer to its own bifurcation threshold~\cite{klose2021we,kronke2020dynamics,wunderling2024climate,brovkin2021past,klose2020emergence}. As anthropogenic climate change and land-use pressures intensify, the likelihood of multiple interacting climate, ecological, and Earth-system tipping elements increases, amplifying the risk of compound and cascading impacts~\cite{boers2021critical,rocha2018cascading,lenton2024remotely,lenton2022resilience,van2024physics}. Characterizing these coupled dynamics is therefore crucial both for anticipating and preventing harmful bifurcation-induced shifts and for strategically triggering desirable tipping opportunities, such as rapid decarbonization or ecological restoration.

\subsection{Rate-induced tipping}
\label{sec:R}
The same parameter shift can lead to different long-term outcomes depending on how rapidly it occurs~\cite{ashwin2017parameter}. To isolate the effect of rate, we set $\epsilon=0$ in~\eqref{eq:master_equation} to exclude the stochasticity and prescribe $\mu(t)=\mu_r(t):=\Lambda(rt)$. The system then reduces to
\begin{equation}
    \dot{x}=f\bigl(x,\Lambda(rt)\bigr),
    \qquad x\in\mathbb{R}^n,\quad r>0,
    \label{eq:nonautonomous}
\end{equation}
where the parameter profile $\Lambda\colon\mathbb{R}\to\mathbb{R}^p$ and $r$ is the rate parameter governing how rapidly the parameter changes in time. Let $s=rt$ denote the rescaled time; then the instantaneous rate of change is $\dot{\mu}_r(t)=r\Lambda'(s)$ wherever the derivative exists~\cite{ritchie2023rate}.

We assume that $f$ is sufficiently smooth and that, for each $r>0$, solutions of~\eqref{eq:nonautonomous} exist for all $t\geq t_0$ and any initial condition $x(t_0)=x_0\in\mathbb{R}^n$. Let $\Lambda$ be continuous and piecewise $C^1$, with bounded derivative wherever defined and limits $\lim_{s\to\pm\infty}\Lambda(s)=\mu^\pm$. Suppose that the associated frozen system $\dot{x}=f(x,\bar\mu)$, with $\bar\mu$ held fixed, admits a continuous path $X(t)$ of quasi-static equilibrium (QSE) along $\Lambda$ such that 
\begin{equation*}
    f\bigl(X(s),\Lambda(s)\bigr)=0, \qquad \lim_{s\to\pm\infty}X(s)=X^\pm.
\end{equation*}
We assume uniform stability along this path. Specifically, for some $\alpha>0$, every eigenvalue $\lambda$ of $D_xf(X(s),\Lambda(s))$ satisfies $\operatorname{Re}\lambda\leq-\alpha$ for all $s\in\mathbb R$. The bound extends to $D_xf(X^\pm,\mu^\pm)$ by continuity. Thus the selected equilibrium remains a hyperbolic sink throughout the shift. The curve $X(rt)$ generally does not solve~\eqref{eq:nonautonomous}, since the vector field vanishes along it even as the equilibrium moves.

For each $r>0$, let $x_r(t;t_0,x_0)$ denote the solution of system~\eqref{eq:nonautonomous} satisfying $x_r(t_0;t_0,x_0)=x_0$. We now define the rate-induced tipping.
\begin{definition}[Local Pullback Attractor]
\label{def:pullback}
A solution $x_r^P(t)$ of system~\eqref{eq:nonautonomous}, defined for all $t\in\mathbb{R}$, is called a \emph{local pullback attractor} associated with the past-limit equilibrium $X^-$ if
\begin{equation}
    \lim_{t\to-\infty}x_r^P(t)=X^-,
    \label{eq:pullback_past}
\end{equation}
and there exists a neighborhood $U$ of $X^-$ such that, for every fixed $t\in\mathbb{R}$ and every $x_0\in U$,
\begin{equation}
    \lim_{t_0\to-\infty}
    \bigl\|x_r(t;t_0,x_0)-x_r^P(t)\bigr\|=0.
    \label{eq:pullback}
\end{equation}
\end{definition}

Under the above assumptions, for each $r>0$, there exists a unique local pullback attractor $x_r^P(t)$ associated with the hyperbolic stable equilibrium $X^-$ of the past-limit system~\cite{ashwin2017parameter}. We say that $x_r^P(t)$ \emph{end-point tracks} the QSE path $X(s)$ if
\begin{equation}
    \lim_{t\to+\infty}x_r^P(t)=X^+.
    \label{eq:rtip_endpoint}
\end{equation}
End-point tracking allows substantial transient deviations from the moving equilibrium $X(rt)$ during the parameter shift. A stronger notion, referred to as \emph{$\delta$-close tracking}, requires that, for a prescribed $\delta>0$,
\begin{equation}
    \bigl\|x_r^P(t)-X(rt)\bigr\|<\delta, \qquad \text{for all } t\in\mathbb{R}.
    \label{eq:rtip_close_tracking}
\end{equation}
For smooth parameter shifts along a uniformly stable equilibrium branch, both forms of tracking hold for sufficiently small $r>0$~\cite{ashwin2017parameter,wieczorek2023rate}.

\begin{definition}[Rate-induced tipping]
Fix the parameter profile $\Lambda$ and the uniformly stable QSE path $X$ connecting $X^-$ to $X^+$. We say that~\eqref{eq:nonautonomous} exhibits \emph{rate-induced tipping} (R-tipping) from $X^-$ along this path if there exist $0<r_0\leq r_1<\infty$ such that, as $t\to+\infty$,
\begin{equation*}
    \begin{aligned}
    x_r^P(t) &\to X^+
        \quad \text{for every }0<r<r_0, \quad \text{and} \quad
    x_{r_1}^P(t) \not\to X^+.
\end{aligned}
\end{equation*}
\end{definition}
It is important to note that R-tipping does not always depend monotonically on the rate of parameter change. A system may exhibit tipping at intermediate rates but recover end-point tracking at higher rates~\cite{ashwin2017parameter}. Consequently, R-tipping cannot, in general, be characterized by a single critical rate above which tipping necessarily occurs. 

Some formulations of irreversible R-tipping require the trajectory to converge to a different equilibrium at the first loss of end-point tracking~\cite{ashwin2017parameter}. Our definition accommodates more general long-term outcomes, including convergence to periodic attractors. We next illustrate R-tipping using a canonical example in which a single critical rate separates end-point tracking from convergence to an alternative stable equilibrium.

\begin{figure}[ht]
    \centering
    \includegraphics[width=\linewidth]{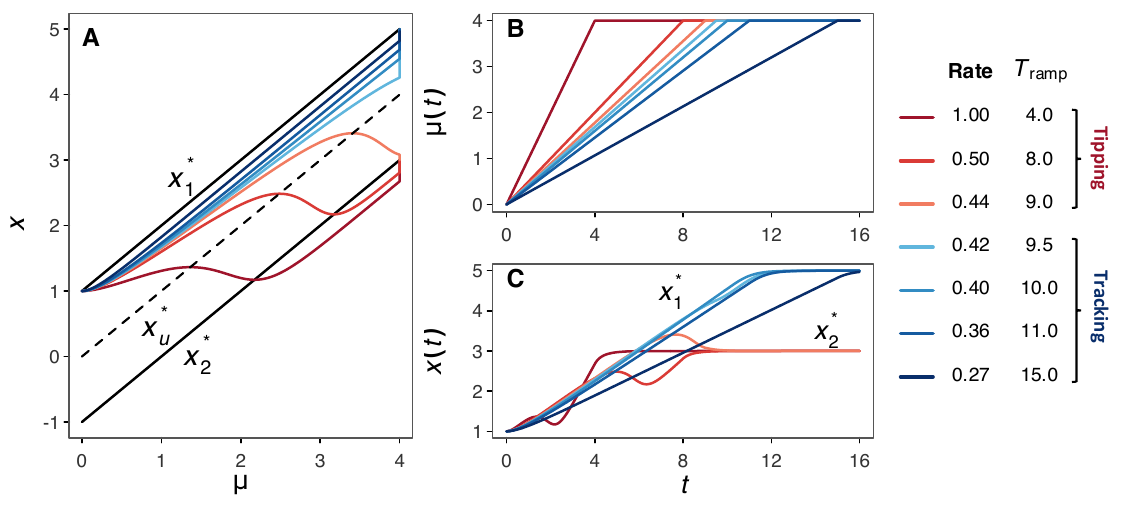}
    \caption{Rate-induced tipping in a shifted double-well system. (A) Frozen-parameter equilibria of system~\ref{eq:rtip_frozen}, showing two stable branches ($x^*_1$ and $x^*_2$, solid black) separated by an unstable branch (dashed black). Coloured curves overlay the trajectory $(\mu(t),x(t))$ for piecewise-linear ramps; different colours correspond to different ramp rates. (B-C) Corresponding time series of $\mu(t)$ and $x(t)$. Slow ramps track the moving stable equilibrium, whereas sufficiently fast ramps cause the state to lose tracking and tip from $x^*_1$ to the alternative stable branch $x^*_2$.}
    \label{fig:rtipping}
\end{figure}

\begin{example}[A Canonical R-tipping Example]\label{ex:rtip}
Consider the frozen system
\begin{equation}
    \dot{x}=(x-\mu)-(x-\mu)^3, \qquad \mu\in[0,L], \quad L>1.
    \label{eq:rtip_frozen}
\end{equation}
For each $\mu$, the system admits two stable equilibria, $x_1^*(\mu)=\mu+1$ and $x_2^*(\mu)=\mu-1$, separated by an unstable equilibrium $x_u^*(\mu)=\mu$ that forms the basin boundary (Fig.~\ref{fig:rtipping}A). Both stable equilibria persist and retain their stability throughout the parameter range.

We introduce a piecewise-linear parameter shift from $\mu^-=0$ to $\mu^+=L$, yielding the nonautonomous system
\begin{equation}
    \dot{x}=(x-\mu(t))-(x-\mu(t))^3,
    \quad \mu(t)=
    \begin{cases}
        0, & t<0,\\[4pt]
        rt, & 0\leq t\leq T_{\mathrm{ramp}},\\[4pt]
        L, & t>T_{\mathrm{ramp}},
    \end{cases}
    \label{eq:rtip_nonauto}
\end{equation}
where $r=L/T_{\mathrm{ramp}}$ denotes the ramp rate (Fig.~\ref{fig:rtipping}B). 

Consider the upper stable QSE path connecting $X^-=1$ to $X^+=L+1$. For sufficiently small $r$, the associated local pullback attractor $x_r^P(t)$ end-point tracks this path. As $r$ increases, the trajectory increasingly lags behind the moving equilibrium. Above a critical rate $r_c$, the trajectory crosses the moving basin boundary and converges to the alternative stable equilibrium $L-1$ (Fig.~\ref{fig:rtipping}C).

For $L=4$, the critical rate is numerically determined to be $r_c\in(0.42,0.44)$. At this rate, the trajectory reaches the unstable equilibrium $x_u^*(L)=L$ precisely when the ramp ends. Thus, varying the rate of parameter change alone induces a loss of end-point tracking without any bifurcation of the frozen system, consistent with our definition.
\end{example}

\subsection{Noise-induced tipping}
\label{sec:N}

Not all abrupt transitions in dynamical systems result from slow parameter drift or deterministic bifurcations. Some arise purely from stochastic fluctuations while system parameters remain fixed. \emph{Noise-induced tipping} (N-tipping) denotes rare, noise-driven escapes from the basin of attraction of one deterministic attractor to another. In this scenario, the invariant sets of the underlying deterministic dynamics remain unchanged. Stochastic fluctuations can drive the state across a basin boundary, leading to a transition between alternative attractors. Under weak noise, such systems typically exhibit metastability, with sample paths spending long periods near individual attractors and occasionally moving between their basins of attraction. This mechanism differs from \emph{bifurcation-induced tipping}, in which an attractor loses stability or disappears as parameters vary, and from \emph{rate-induced tipping}, in which parameter changes are too rapid for the system to track a branch of attractors. Ashwin et al.~\cite{ashwin2012tipping} provide a unified classification of bifurcation-, rate-, and noise-induced tipping.

Noise-induced tipping has been studied across a wide range of complex systems. In ecology, demographic or environmental stochasticity can drive populations across basin boundaries between alternative stable states \cite{dakos2013flickering} or lead to population extinction \cite{melbourne2008extinction,ovaskainen2010stochastic}. In climate dynamics, Hasselmann's paradigm treats fast weather variability as stochastic forcing acting on slower climate components \cite{hasselmann1976stochastic}. Energy-balance climate models provide a framework for studying transitions between alternative climatic states \cite{north1981energy,benzi1982stochastic}. Related mechanisms involving both noise and weak periodic forcing, such as stochastic resonance, have been proposed to explain abrupt climatic changes, including Dansgaard--Oeschger events \cite{alley2003abrupt,ganopolski2002abrupt}. Noise-induced transitions have also been investigated in models of collective opinion dynamics \cite{castellano2009statistical}.

\subsubsection{Formal definition of N-tipping}
We model noise-induced tipping within the framework of It\^o diffusions. For $X_t=x(t)\in\mathbb{R}^n$ and a standard Wiener process $W_t \in \mathbb{R}^m$, consider
\begin{equation}
\mathrm{d}x(t) \;=\; f(x(t))\,\mathrm{d}t \;+\; \sqrt{2\epsilon}\,\sigma(x(t))\,\mathrm{d}W(t),
\label{eq:sde}
\end{equation}
where $f:\mathbb{R}^n\to\mathbb{R}^n$ is the drift, $\sigma:\mathbb{R}^n\to\mathbb{R}^{n\times m}$ the noise coefficient, and $\epsilon\ge0$ scales the overall noise intensity. For convenience, we write $D(x):=\sigma(x)\sigma(x)^\top$ for the diffusion tensor, which is symmetric and positive semidefinite. The model covers both additive noise ($\sigma(x)\equiv\sigma_0$) and multiplicative noise ($\sigma$ state-dependent). Throughout, we assume standard conditions (i.e., local Lipschitz continuity and linear growth of $f$ and $\sigma$) that ensure a unique, non-explosive strong solution from any initial state. Setting $\epsilon=0$ (or $\sigma\equiv0$) suppresses randomness and recovers the deterministic system $\dot x=f(x)$, which we assume possesses well-defined attractors and basins of attraction.

Here, we focus on multistable systems in which the deterministic flow admits at least two distinct compact attractors $A$ and $B$, with basins of attraction $\mathcal{B}(A)$ and $\mathcal{B}(B)$, respectively. For small $\epsilon>0$, sample paths typically spend long periods near one attractor and may occasionally cross a basin boundary into the basin of another attractor. For small $\epsilon$, trajectories typically spend long intervals fluctuating near one attractor and may occasionally cross the basin boundary into the basin of attraction of another attractor. Such rare basin crossings may lead to N-tipping.

For sufficiently small $\delta>0$, define
\begin{equation}
S_A^\delta:=\{x\in \mathcal{B(}A):\mathrm{dist}(x,A)\le\delta\},\quad S_B^\delta:=\{x\in \mathcal{B(}B):\mathrm{dist}(x,B)\le\delta\},
\end{equation}
where $\operatorname{dist}(x,A):=\inf_{y\in A}\|x-y\|$ denotes the Euclidean distance from $x$ to the set $A$. Let
\[
\tau_{B,\delta,1}^{\textrm{hit}}
:= \inf\{t\ge0:X_t\in S_B^\delta\}.
\]
For $k\ge1$, define recursively
\begin{align*}
\tau_{B,\delta,k}^{\textrm{exit}}
&:= \inf\{t>\tau_{B,\delta,k}^{\textrm{hit}}:
X_t\notin S_B^{2\delta}\},\\
\tau_{B,\delta,k+1}^{\textrm{hit}}
&:= \inf\{t\ge\tau_{B,\delta,k}^{\textrm{exit}}:
X_t\in S_B^\delta\},
\end{align*}
with the convention $\inf\varnothing=+\infty$.
\begin{definition}[Noise-induced tipping event]
\label{def:NtippingEvent}
Fix a time horizon $T>0$, a neighborhood radius $\delta>0$,
and a dwell-time threshold $\theta>0$.
Given $X_0\in \mathcal{B}(A)$, we say that an N-tipping
event from $A$ to $B$ occurs on $[0,T]$ if, for some $k\ge1$,
the sample branch of \eqref{eq:sde} satisfies:
\begin{itemize}\itemsep 0pt
\item \textbf{Sustained residence near $B$:}
$\tau_{B,\delta,k}^{\textrm{exit}}
\ge \tau_{B,\delta,k}^{\textrm{hit}}+\theta$;
\item \textbf{Occurrence by the horizon:}
$\tau_{B,\delta,k}^{\textrm{hit}}+\theta\le T$.
\end{itemize}
\end{definition}
\noindent\emph{Remark.}
The use of nested neighborhoods prevents repeated crossings of a single neighborhood boundary from being counted as separate visits. The dwell-time condition excludes brief visits near $B$. The choice of $\delta$ and $\theta$ depends on the local dynamics near $B$ and the time scale of interest.

Given the pathwise definition, the tipping probability over a horizon $T$ is
\begin{equation*}
P_{\mathrm{tip}}(T)
:=\mathbb{P}\left\{
\exists\,k\ge1:
\tau_{B,\delta,k}^{\textrm{exit}}
\ge\tau_{B,\delta,k}^{\textrm{hit}}+\theta,\quad
\tau_{B,\delta,k}^{\textrm{hit}}+\theta\le T
\right\}.
\end{equation*}
Equivalently, $P_{\mathrm{tip}}(T)$ is the probability that an $A\!\to\!B$ tipping event occurs on $[0,T]$ under Definition~\ref{def:NtippingEvent}. As $\epsilon\to0$, under appropriate metastability assumptions for a direct transition from $A$ to $B$, the first hitting time $\tau_{B,\delta,1}^{\textrm{hit}}$, normalized by its mean, is asymptotically exponentially distributed for initial states near $A$. Its mean scales exponentially as $\exp\{(\Delta V+o(1))/\epsilon\}$, where $\Delta V$ is the relevant quasipotential barrier \cite{FreidlinWentzell2012}.

\subsubsection{Escape dynamics and large deviations}\label{sec:NTip-largeDev}
Freidlin-Wentzell (FW) large deviation theory provides a mathematical framework for studying noise-induced transitions in the small-noise regime \cite{FreidlinWentzell2012,dembo2009large}. It characterizes the probabilities of rare fluctuations through an action functional and provides the basis for determining dominant escape paths and transition rates.

Under \eqref{eq:sde} with diffusion tensor $D(x):=\sigma(x)\sigma(x)^\top$, the action of an absolutely continuous path $\phi:[0,T]\to\mathbb{R}^n$ is
\begin{equation}\label{eq:FW-action}
I_{0,T}(\phi)\;=\;\frac{1}{4}\int_{0}^{T}\!\big\langle \dot\phi(t)-f(\phi(t)),\,D(\phi(t))^{-1}\big(\dot\phi(t)-f(\phi(t))\big)\big\rangle\,\mathrm{d}t,
\end{equation} 
and $I_{0,T}(\phi)=+\infty$ otherwise. This expression assumes that $D(\phi(t))$ is positive definite for almost every $t\in[0,T]$. In degenerate cases, the action should be interpreted through the associated control representation, or equivalently through the Moore-Penrose pseudoinverse on the range of $D$. In the latter case, $I_{0,T}(\phi)=+\infty$ unless $\dot\phi(t)-f(\phi(t))\in\operatorname{Range}D(\phi(t))$ for almost every $t$.

The associated quasipotential from an attractor $A$ to a point $x$,
\begin{equation}\label{eq:quasipotential}
V_A(x)\;:=\;\inf_{T>0}\ \inf\Big\{\,I_{0,T}(\phi)\ :\ \phi(0)\in A,\ \phi(T)=x\,\Big\},
\end{equation}
plays the role of an effective energy landscape: it measures the least action needed to reach $x$ from $A$ and governs
the likelihood of rare transitions as $\epsilon\to0$. In gradient systems with additive, isotropic noise ($f=-\nabla U$, $D\equiv I$), for an attracting equilibrium $A$ and $x\in\mathcal{B}(A)$, one has $V_A(x)=U(x)-U(A)$; in non-gradient settings with sufficiently smooth coefficients and positive definite $D$, $V_A$ satisfies the stationary Hamilton-Jacobi equation wherever it is differentiable, and smooth action-minimizing transition paths solve the associated Hamiltonian system.

What matters for basin escape is the minimal barrier along the basin boundary, $\Delta V_A:=\inf_{x\in\partial \mathcal{B(}A)}V_A(x)$, which sets the dominant small-noise scaling of residence times. If $U$ is a bounded domain with smooth boundary containing $A$, with $A\subset U\Subset \mathcal{B(}A)$ and the deterministic vector field points inward on $\partial U$, define$\tau_U:=\inf\{t\geq0: X_t\notin U\}$ and $\Delta V_U:=\inf_{x\in\partial U}V_A(x)$.  Under the standard Freidlin-Wentzell exit-time assumptions, for $x\in U$, we have
\begin{equation}\label{eq:FW-escape-time}
\lim_{\epsilon\to0}\epsilon\log\mathbb{E}_x[\tau_U]
=\Delta V_U.
\end{equation}
For escape from the entire basin $\mathcal{B}(A)$, the corresponding barrier is $\Delta V_A$, provided that the basin-exit assumptions hold \cite{FreidlinWentzell2012,bovier2016metastability}. Thus, deeper basins (large $\Delta V_A$) imply exponentially longer residence times, while shallower basins are more susceptible to noise-induced escape. Exit locations from $U$ concentrate near the minimizers of $V_A$ on $\partial U$. Under additional metastability assumptions, the exit time normalized by its mean is asymptotically exponentially distributed, which yields the approximation $\mathbb{P}\{\tau_U\le T\}\approx 1-\exp(-T/\mathbb E_x[\tau_U])$ on the metastable time scale \cite{day1983exponential,collet2013quasi}. Basin exit does not necessarily imply capture by an alternative attractor. In one-dimensional gradient double-well models with nondegenerate minima and saddle, the familiar Eyring-Kramers law provides more precise asymptotics for interwell transition times, with the exponential rate determined by the quasipotential barrier and the prefactor depending on curvatures at the well and the saddle \cite{kramers1940brownian,gayrard2004metastability}.

In the same regime, successful basin-escape trajectories concentrate near action-minimizing paths that connect a neighbourhood of $A$ to the minimizing exit set on $\partial \mathcal{B}(A)$. Under the above regularity and nondegeneracy assumptions, smooth minimizing paths satisfy the associated Hamiltonian system. They are routes along which $V_A$ rises most economically to the barrier \cite{FreidlinWentzell2012}. In gradient systems with additive, isotropic noise, when the minimum barrier is attained at a saddle connected to the attractor by a relaxation path, the escape route follows the reverse gradient flow from the attractor to that saddle. In contrast, in non-gradient settings, it can align with the underlying drift structure, and forward/backward legs need not coincide. In practice, numerical approaches such as the string method, the minimum action method, and the geometric minimum action method can be used to identify dominant transition paths and estimate the associated barriers without relying on direct Monte Carlo simulation of rare events \cite{weinan2002string,weinan2004minimum,
heymann2008geometric}.

\subsubsection{Practical limitations in high-dimensional or irreversible systems}\label{sec:NTip-highD}
Noise-induced tipping presents several related challenges, particularly when the state space is high-dimensional or the drift departs substantially from a gradient structure. First, basin boundaries may contain multiple saddle points or other invariant sets through which escape can occur. When the differences between quasipotential barriers are small relative to the noise intensity, several routes may contribute to escape, complicating both the prediction of transition rates and exit locations \cite{bovier2016metastability,berglund2006noise}. Second, in irreversible systems, most probable escape trajectories generally differ from time-reversed relaxation paths, and Eyring-Kramers-type asymptotics may involve additional corrections to the prefactor \cite{bouchet2016generalisation}. Third, anisotropic or degenerate diffusion affects the quasipotential and the dominant escape paths. Degeneracy may also restrict the set of reachable boundary points \cite{FreidlinWentzell2012}. Fourth, computing the quasipotential and sampling rare transitions become increasingly difficult as the dimension of the system increases. Model reduction and slow-fast approximations may help address these difficulties \cite{pavliotis2008multiscale}. Finally, extensions beyond the finite-dimensional autonomous diffusion framework, including coloured forcing with finite correlation time, non-Gaussian jump noise, weak parameter drift superposed on noise, and spatially extended dynamics, may require substantial modifications of classical escape theory \cite{haunggi1994colored,imkeller2006first, chechkin2007barrier,berglund2006noise}. In spatially extended systems, transitions may involve nucleation and front propagation \cite{weinan2004minimum}. 

Even when escape rates can be estimated reliably, anticipating
the timing of an individual transition remains challenging.
We discuss the implications for early warning signals in
Section~\ref{sec:ews}.

%From a monitoring perspective, these issues also limit the effectiveness of CSD-based EWS. For noise-induced tipping with fixed parameters, the linearized stability of the resident attractor does not necessarily deteriorate before escape. Small fluctuations remain governed by the same local spectrum; hence, CSD-based trends in EWS need not appear \cite{kuehn2011mathematical}. In the small-noise metastable regime, escape times are often approximated by an exponential distribution. The timing of individual transitions is inherently uncertain, and predictions are naturally probabilistic \cite{hanggi1990reaction, FreidlinWentzell2012}. If effective barriers decrease or noise intensity increases without a nearby bifurcation, systems may exhibit flickering: intermittent switching between alternative basins. Flickering may indicate an increased risk of transition \cite{scheffer2009early, dakos2013flickering}. However, such patterns do not necessarily indicate an approaching bifurcation and may be difficult to distinguish from fluctuations arising by chance \cite{boettiger2012early}. Estimating transition rates from time series generally requires sufficiently long observations containing multiple switching events.

\subsection{Phase-induced tipping}
\label{sec:P}
In an oscillatory system, the same change in environmental conditions can have different long-term consequences depending on when it occurs within the cycle~\cite{alkhayuon2021phase, alkhayuon2023stochastic}. For example, a reduction in prey resources may lead to extinction when prey are declining rapidly but allow predator-prey oscillations to persist when prey are recovering~\cite{alkhayuon2021phase}. This dependence of tipping on the phase of an oscillatory state is referred to as \emph{phase-induced tipping} (P-tipping). Here, we focus on irreversible P-tipping following a single abrupt parameter shift.

Setting $\epsilon=0$ in system~\eqref{eq:master_equation}, we consider
\begin{equation}
    \dot{x}=f(x,\mu(t)), \qquad
    \mu(t)=
    \begin{cases}
        \mu_1, & t<t_1,\\[4pt]
        \mu_2, & t\geq t_1,
    \end{cases}
    \label{eq:ptip_switch}
\end{equation}
where $\mu_1,\mu_2\in\mathbb{R}^p$ are fixed and distinct. Assume that $f$ is $C^1$ and that solutions exist globally in forward time.

Suppose that the associated frozen system
\begin{equation*}
        \dot{x}=f(x,\bar{\mu})
\end{equation*}
admits a $C^1$ family of hyperbolic attracting limit cycles $\Gamma(\bar{\mu})$ along a parameter path connecting $\mu_1$ and $\mu_2$. Denote the corresponding limit cycles by $\Gamma_1=\Gamma(\mu_1)$ and $\Gamma_2=\Gamma(\mu_2)$. This assumption ensures that the attracting limit cycle persists throughout the parameter path without undergoing a bifurcation.

Let $q_1(t)$ be a periodic solution tracing $\Gamma_1$ with period $T_1$. Then we have $q_1(t+T_1)=q_1(t)$ and $\Gamma_1=\{q_1(t):0\leq t<T_1\}$. Choosing $q_1(0)$ as the reference point, we define the phase of the oscillation by $\theta=2\pi t/T_1 \pmod{2\pi}$, so that one complete oscillation corresponds to a phase change of $2\pi$. The limit cycle $\Gamma_1$ can then be parametrized by
\begin{equation}
    \gamma_1(\theta) =q_1\left(\frac{T_1\theta}{2\pi}\right), \qquad
    \theta\in[0,2\pi).
    \label{eq:ptip_phase}
\end{equation}

We fix the parameter shift $\mu_1\to\mu_2$ and vary the phase $\theta$ at which the shift occurs. Since the system state remains continuous at the switching time,
\begin{equation*}
     x(t_1^-)=x(t_1^+)=\gamma_1(\theta).
\end{equation*}

The long-term behaviour of the system following the shift therefore depends on the position of $\gamma_1(\theta)$ relative to the basin of attraction of $\Gamma_2$, denoted by $\mathcal{B}_2:=\mathcal{B}_{\mu_2}(\Gamma_2)$.

\begin{definition}[Phase-Induced Tipping]
\label{def:ptip}
For the parameter shift in~\eqref{eq:ptip_switch},
define the sets of tracking and tipping phases by
\begin{equation}
\begin{aligned}
    \Theta_{\mathrm{track}} &:=\left\{\theta\in\mathbb{T}: \gamma_1(\theta)\in\mathcal{B}_2\right\},\\[4pt]
    \Theta_{\mathrm{tip}} &:=\left\{\theta\in\mathbb{T}:\gamma_1(\theta)\notin\overline{\mathcal{B}_2}\right\}.
\end{aligned}
\label{eq:ptip_phases}
\end{equation}
The system exhibits \emph{phase-induced tipping}
(P-tipping) from $\Gamma_1$ if
\begin{equation*}
    \Theta_{\mathrm{track}}\neq\varnothing
    \quad\text{and}\quad
    \Theta_{\mathrm{tip}}\neq\varnothing.
\end{equation*}
\end{definition}

Geometrically, P-tipping occurs when part of the initial limit cycle $\Gamma_1$ lies inside the basin of attraction of $\Gamma_2$, while another part lies outside its closure, as illustrated in Figure~\ref{fig:Accumulated_Publications_Tipping_Mechanism}E. This geometric configuration underlies the concept of \emph{partial basin instability}~\cite{alkhayuon2021phase}. 

Consider, in particular, a bistable system in which $\Gamma_2$ coexists with an alternative attractor $B$ at $\mu_2$. Suppose that the basin of attraction $\mathcal{B}_{\mu_2}(B)$ is open and disjoint from $\mathcal{B}_2$. The set of phases from which the parameter shift leads to $B$ is given by
\begin{equation*}
    \Theta_B:=\left\{\theta\in\mathbb{T}:\gamma_1(\theta)\in\mathcal{B}_{\mu_2}(B)\right\}
    \subseteq\Theta_{\mathrm{tip}}.
\end{equation*}
P-tipping from $\Gamma_1$ to $B$ occurs if and only if both $\Theta_B$ and $\Theta_{\mathrm{track}}$ are nonempty, or equivalently, if $\Gamma_1$ intersects both basins of attraction. Consequently, the same parameter shift can lead to convergence to either $\Gamma_2$ or $B$, depending on the phase at which it occurs.

\subsection{Frequency-induced tipping}
Ecological systems experience environmental fluctuations on multiple timescales, from daily temperature cycles and seasonal shifts to longer-term climate variability associated with the Pacific Decadal Oscillation, the North Atlantic Oscillation, and the El Niño-Southern Oscillation~\cite{stenseth2003studying}. As temperature, humidity, and precipitation fluctuate, they can affect intrinsic population growth rates, carrying capacities, and organismal health. The magnitude and timing of these ecological responses depend in part on the strength and frequency of the underlying climatic fluctuations.

Previous studies have shown that an ecological system can exhibit different dynamics when external conditions periodically vary. For instance, large-amplitude oscillations in carrying capacity can result in population cycles with the same period, while oscillations in the growth rate do not alter the system's qualitative behaviour~\cite{nisbet1976population}. Periodic forcing can also increase population size through a resonance-like response~\cite{blarer1999resonance}. In a spruce budworm model, periodic variation in the growth rate can induce transitions between outbreak and refuge states, with tipping probability peaking at an intermediate forcing frequency for some conditions~\cite{basak2024partial}. Alkhayuon \textit{et al.}~\cite{alkhayuon2021phase,alkhayuon2023stochastic} proposed P-tipping, where the periodic disturbance in cyclic predator-prey ecosystems can cause extinction when a trajectory starts from a particular limit cycle phase of the attractor. In the Rosenzweig-MacArthur model with an Allee effect, for instance, varying the growth rate in a piecewise constant manner can drive the system from a state of coexistence and oscillation to one of extinction~\cite{alkhayuon2021phase}.

In addition to the phase at which a disturbance occurs, the frequency of periodic forcing can influence whether a system tips. A change in frequency can trigger a critical transition even when the forcing amplitude remains fixed. Such a transition cannot be explained by the magnitude of the forcing alone.  For simplicity, we first formulate frequency-induced tipping (F-tipping) under sinusoidal forcing.

\begin{definition}[Frequency-induced tipping]
Consider the nonautonomous system
\begin{equation}
  \dot{x}=f(x,\mu(t)),\quad x\in\mathbb{R}^n,
  \label{Eq: F_tipping}
\end{equation}
with periodically varying scalar parameter $\mu(t)=\mu_0+A\sin(2\pi t/T)$, where $A,T>0$. For each fixed parameter value $\mu\in[\mu_0-A,\mu_0+A]$, assume that the corresponding frozen system $\dot{x}=f(x,\mu)$ has $m>1$ hyperbolic attracting equilibria $x_i^*(\mu)$, $i=1,2,\ldots,m$, each varying smoothly with respect to $\mu$. Let $x(t;x_0,\mu)$ denote the solution of the frozen system with initial condition $x_0$. For each $x_i^*(\mu)$, define its basin of attraction
\begin{equation*}
    \mathcal{B}_i(\mu)=\{x_0:\lim_{t\to\infty}x(t;x_0,\mu)=x_i^*(\mu)\}.
\end{equation*}
Let $P_T$ denote the time-$T$ map of the periodically forced system at a fixed initial forcing phase. Let $\mathcal{A}_i(T)$ denote, when it exists, an attracting invariant set of $P_T$ associated with the dynamical regime represented by $x_i^*(\mu)$. The system exhibits frequency-induced tipping (F-tipping) if there exist $i\neq j$, an initial condition $x_0$, and two forcing periods $T_1\neq T_2$ such that
\begin{equation*}
x_0\in\mathcal{B}_i(\mu_0-A)
\cap\mathcal{B}_i(\mu_0+A),
\end{equation*}
and
\begin{equation*}
x_0\in\mathcal{B}_{P_{T_1}}(\mathcal{A}_i(T_1)),
\quad
x_0\in\mathcal{B}_{P_{T_2}}(\mathcal{A}_j(T_2)),
\end{equation*}
where $\mathcal{B}_{P_T}$ denotes the basin of attraction under $P_T$, with the forcing amplitude and initial phase held fixed.
\end{definition}
The dynamical regimes must be specified consistently across forcing periods, for example, extinction, prey-only survival, and coexistence in a predator-prey system. We consider sinusoidal forcing for analytical simplicity, as its single frequency facilitates the investigation of resonant responses arising from the interaction between external forcing and the intrinsic oscillatory dynamics of the system. More generally, the definition of F-tipping extends naturally to other forms of periodic forcing, including asymmetric oscillations and periodic pulses, provided that the waveform, amplitude, and initial forcing phase are held fixed while varying the forcing period.

It is worth noting that F-tipping may overlap with rate- and
phase-induced tipping, since changing the forcing frequency
also affects the rate of parameter variation and the timing
of successive perturbations relative to the system's intrinsic
oscillations.

\subsubsection{Canonical example: Predator-prey model with Allee effect}
Consider the following predator-prey model
\begin{equation}
\left\{
\begin{aligned}
\dot N &= rN\left(1-\frac{N}{K}\right)\theta(N-N_a)-rN\theta(N_a-N)-aNP\theta(P-P_a),\\
\dot P &= baNP\theta(P-P_a)-mP,
\end{aligned}
\right.
\label{Ftipping_predator_prey_model}
\end{equation}
where $(N(t),P(t))$ denotes the state of the system at time $t$, with $N(t)$ and $P(t)$ representing the prey and predator population densities, respectively. The parameter $r$ denotes the intrinsic growth rate of the prey, $K$ is the environmental carrying capacity for the prey population, and $N_a$ is the prey Allee threshold, that is, the critical population level below which the prey cannot sustain normal growth. For the predator population, $a$ denotes the attack rate, $b$ is the conversion efficiency that quantifies how effectively consumed prey are converted into predator growth, $P_a$ is the predator threshold above which predation becomes active, and $m$ is the predator's natural mortality rate. The function $\theta(\cdot)$ is a Heaviside step function that represents the Allee effect. Accordingly, when the prey population exceeds the Allee threshold, that is, $N>N_a$, its intrinsic growth follows logistic dynamics. Below the threshold, the prey population declines at least exponentially. Similarly, when the predator population exceeds the threshold $P_a$, predation becomes active, and prey are consumed at a rate of $aNP$. This model idealizes two empirically documented threshold mechanisms: (i) a strong Allee effect in the prey, as seen in mate-limited or colonial species such as invading gypsy moths or colonial birds~\cite{gascoigne2009dangerously, mooring2004vigilance}, and (ii) a minimum effective predator density/group-size threshold, as seen in cooperative predators such as wolves and African wild dogs~\cite{courchamp2001crucial}.

\begin{figure}
    \centering
    \includegraphics[width=\linewidth]{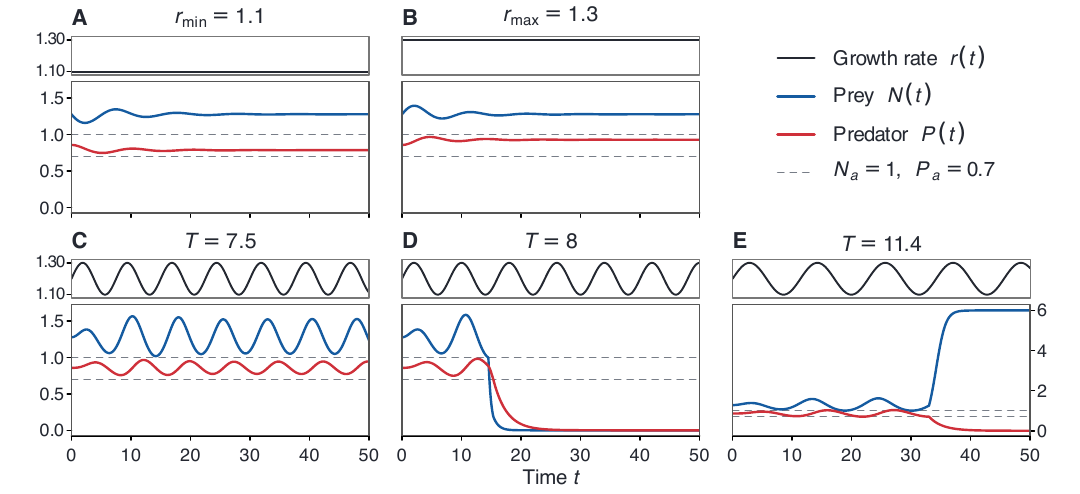}
    \caption{Frequency-induced tipping in the predator-prey system~\eqref{Ftipping_predator_prey_model}. The upper and lower plots in each panel show the prey growth rate $r(t)$ and the corresponding population dynamics of the prey $N(t)$ (blue) and predator $P(t)$ (red), respectively. Dashed horizontal lines indicate the Allee thresholds $N_a$ and $P_a$. (A-B) Both species coexist under constant growth rates $r_{\min}=1.1$ and $r_{\max}=1.3$. (C-E) Under periodic forcing $r(t)=r_0+A\sin(2\pi t/T)$, varying the forcing period $T$ leads to three distinct long-term outcomes: coexistence ($T=7.5$), extinction of both species ($T=8$), and prey-only persistence ($T=11.4$). Parameter values are $r_0=1.2$, $A=0.1$, $K=6$, $a=1.1$, $b=0.32$, $m=0.45$, $N_a=1$, and $P_a=0.7$. All simulations start from the coexistence equilibrium of the frozen system at $r=r_0$, given by $N(0)=m/(ab)$ and $P(0)=(r_0/a)(1-m/(abK))$. Note the different vertical scale for population densities in panel~(E), indicated by the right-hand axis.}
    \label{fig:Ftipping_example_continuous}
\end{figure}

When $0<N_a<\frac{m}{ab}<K$ and $0<P_a<\frac{r}{a}(1-\frac{m}{abK})$, the frozen system~\eqref{Ftipping_predator_prey_model} has three locally asymptotically stable equilibria corresponding to extinction $(0,0)$, prey-only $(K,0)$, and coexistence $\left(\frac{m}{ab}, \frac{r}{a}\left(1-\frac{m}{abK}\right)\right)$. Specifically, the natural period of the coexistence equilibrium is 
\begin{equation*}
    T_n=\frac{2\pi}{\sqrt{mr\left(1-\frac{m}{baK}\right)-\frac{r^2m^2}{4a^2b^2K^2}}}.
\end{equation*}
We vary the prey growth rate periodically as $r(t)=r_0+A\sin(2\pi t/T)$ and hold all other model parameters fixed. We assume $r_0>A>0$ and $P_a<\frac{r_0-A}{a}(1-\frac{m}{abK})$, so the frozen coexistence equilibrium remains locally asymptotically stable throughout the forcing range $[r_0-A,r_0+A]$. Starting from the coexistence equilibrium at $r_0$, we vary only the forcing period $T$. When $T$ is close to $T_n$, the system tips. Depending on $T$, the system approaches extinction or the prey-only equilibrium, or both species persist (Figure~\ref{fig:Ftipping_example_continuous}). Further simulation details and the Filippov analysis are given in~\cite{gao2026frequency}.

\section{Early warning signals and detection methods}
\label{sec:ews}
The mechanisms discussed above explain how tipping can occur. Whether observations can reveal an approaching transition in time for intervention remains a major research challenge~\cite{scheffer2012anticipating}. One common approach is to look for early warning signals (EWS), often by tracking statistical changes in an observed time series. Many of these signals arise from \emph{critical slowing down} (CSD)~\cite{dakos2008slowing}. As a stable equilibrium approaches certain local bifurcations, the system takes longer to return to equilibrium after a small perturbation~\cite{wissel1984universal, scheffer2012anticipating}. Because perturbations decay more slowly, successive observations tend to become more strongly correlated. Rising lag-1 autocorrelation is therefore a common indicator of CSD. Variance can also increase if the perturbation intensity remains roughly constant.

Evidence for these signals comes from several sources. In controlled experiments, changes in fluctuations have provided warning of population collapse~\cite{dai2012generic}, and whole-ecosystem observations have revealed warning signals before a lake regime shift~\cite{carpenter2011early}. Dynamical models provide a complementary setting in which to test how indicator performance varies with underlying dynamics~\cite{gao2025early, chakraborty2024early}. The range of indicators extends beyond variance and lag-1 autocorrelation. Changes in skewness, spectral reddening, and flickering between states can also carry information about an approaching transition, although their interpretation depends on the dynamics that produce them~\cite{guttal2008changing, o2023early} (see Table~\ref{tab:ews_indicators}). 

Spatial early warning signals (SEWS) extend this approach to observations at multiple locations. For instance, SEWS have been used to detect landscape homogenization~\cite{nijp2019spatial} and cyanobacterial blooms in lakes~\cite{butitta2017spatial}. Changes in how strongly neighbouring sites resemble one another, for example, can reveal changes in spatial organization that are difficult to discern from a single time series. Table~\ref{tab:ews_indicators} summarizes several widely used temporal and spatial indicators.

\subsection{Limitations of EWS}
The first limitation concerns what an indicator can reveal about the tipping mechanism. CSD is informative when a system is gradually losing local stability, as can occur before B-tipping. Other mechanisms may not produce this precursor~\cite{dakos2015resilience, boettiger2013patterns, adamson2020forecasting}. Consider N-tipping from a stable equilibrium with fixed parameters and constant noise intensity. The linearization at the equilibrium remains unchanged, yet a fluctuation can carry the state across the basin boundary. Escape need not be preceded by a systematic increase in lag-1 autocorrelation or variance~\cite{kuehn2011mathematical, perretti2012regime, dakos2012robustness}. Under the exponential approximation for basin exit times (Section~\ref{sec:NTip-largeDev}), a long residence in the basin does not, by itself, make escape more likely over the next fixed interval~\cite{FreidlinWentzell2012, hanggi1990reaction}. Additionally, in a bistable system, fluctuations can produce repeated switches between alternative states, a phenomenon known as flickering \cite{scheffer2009early, dakos2013flickering}.  Switching can become more frequent as a barrier decreases or noise intensity increases. Such patterns do not necessarily indicate an approaching bifurcation and may be difficult to distinguish from fluctuations arising by chance \cite{boettiger2012early}. Likewise, suppose external forcing is nonstationary or changes too rapidly (R-tipping). In that case, the system may tip without approaching a loss of local stability, thus giving little to no warning in traditional early warning methods~\cite{dakos2015resilience}. Even the expected direction of a trend can depend on the system and the variable observed. For example, variance in infection prevalence can decrease as elimination approaches~\cite{southall2020prospects}.

Interpretation becomes harder when several drivers act together or in succession~\cite{gsell2016evaluating, wunderling2024climate}. For instance, in a shallow lake nearing eutrophication, a long-term increase in nutrients pushes the lake closer to a critical point (B-tipping). At the same time, weather variability may cause the lake to flicker between clear and turbid states (P- or F-tipping). A sudden extreme event, such as a storm or heatwave, might push the lake over the brink (N-tipping, possibly in combination with R-tipping). Empirical evidence from budding yeast experiments further shows that CSD-based EWS can fail when multiple environmental drivers (sucrose limitation and dilution factor) change simultaneously~\cite{dai2015relation}. EWS associated with global bifurcations remain comparatively understudied and are often more challenging to detect~\cite{bury2021deep}. 

Moreover, long transient dynamics can generate abrupt, transition-like shifts in time series, further complicating interpretation (Section~\ref{sec:transient}). A trajectory may spend a long time near the remnant of an equilibrium that has disappeared (a "ghost"), or pass slowly near a saddle before moving away. Over a short observation window, either trajectory can resemble fluctuations around a persistent equilibrium. This review considers the inverse problem. Given an apparently stable record, it can be challenging to distinguish a system at risk of tipping from one already undergoing a long transient. The distinction changes the meaning of a warning, because the abrupt shift visible in the record may occur well after the underlying transition has begun~\cite{hastings2010regime}. 

A second limitation is that EWS reliability depends strongly on data quality, both quantity and accuracy~\cite{perretti2012regime, o2021early, rohde2022applying}. Detecting trends in indicators such as increasing variance, autocorrelation, or skewness typically requires long, high-resolution records that capture gradual slowdowns in recovery~\cite {boers2018early, dakos2012methods, scheffer2009early, carpenter2011early}. Such records are often scarce or costly in empirical settings with constrained sampling~\cite {Lenton2011, drake2010early}. Even when data are available, observational and process noise can obscure weak trends and generate false positives or negatives, particularly in short or irregularly sampled series~\cite{boettiger2012early, dakos2008slowing}. In practice, EWS stability and predictive skill can therefore be fragile, suggesting that relying on statistical indicators alone may be overly optimistic for robust anticipation of catastrophic transitions.

As with classic EWS, the practical reliability of SEWS remains a central concern. In particular, data quality, including the accuracy, density, and completeness of spatial observations, can strongly affect predictive performance. We should interpret SEWS relative to appropriate null models that account for system-specific noise, spatial structure, and observation processes; otherwise, apparent SEWS trends may be over- or under-interpreted~\cite{nijp2019spatial}. Table~\ref{tab:ews_failures} summarizes how the underlying dynamics and the observations can each limit the reliability of EWS.

\begin{sidewaystable}[ht]
\scriptsize
\caption{Examples of limitations of early warning signals. The symbols $\blacktriangle$ and $\bullet$ denote simulations and empirical studies, respectively. AR(1) denotes lag-1 autocorrelation, CV the coefficient of variation, RR the restoring rate, and SD the standard deviation.}
\label{tab:ews_failures}
\centering
\setlength{\tabcolsep}{3pt}
\renewcommand{\arraystretch}{1.16}
\rowcolors{2}{white}{black!5}
\begin{tabular}{@{}
>{\raggedright\arraybackslash\leavevmode}p{.075\linewidth}
>{\raggedright\arraybackslash\leavevmode}p{.10\linewidth}
>{\raggedright\arraybackslash\leavevmode}p{.18\linewidth}
>{\raggedright\arraybackslash\leavevmode}p{.13\linewidth}
>{\raggedright\arraybackslash\leavevmode}p{.201\linewidth}
>{\raggedright\arraybackslash\leavevmode}p{\dimexpr.308\linewidth-10\tabcolsep\relax}@{}}
\toprule
\textbf{Ref.} & \textbf{System} & \textbf{Transition Mechanism} & \textbf{EWS Tested} & \textbf{Key Reasons / Drivers} & \textbf{EWS Performance} \\
\midrule
\cite{hastings2010regime}      $\blacktriangle$ & Generic & Non-CSD regime changes; absence of smooth potentials & AR(1), variance & Many regime changes are not bifurcation with CSD & Do not expect CSD-based EWS when transitions are not CSD. \\
\cite{boettiger2012early}      $\blacktriangle$ & Generic & Stable systems with chance collapses (no tipping) & AR(1), variance & Prosecutor’s fallacy; conditioning on observed collapses & Retrospective ``signals” can arise in stable systems. \\
\cite{perretti2012regime}      $\blacktriangle$ & Generic & CSD expected but masked & AR(1), variance & Short records; observation + process noise; colored noise & Realistic data properties can hide or flip EWS. \\
\cite{boerlijst2013catastrophic}  $\blacktriangle$ & Multivariate model & Bifurcation with a poorly observed slow mode & AR(1), CV & Eigenvector misalignment; perturbation direction; correlated noise & ``Silent catastrophes”: observable variables need not show CSD. \\
\cite{ritchie2016early}        $\blacktriangle$ & Generic & Rate-induced tipping (R-tipping) & AR(1), variance & Fast parameter change; dependence on initial state and basin geometry & EWS assuming slow drift fail for R-tipping. \\
\cite{ditlevsen2010tipping}    $\bullet$        & Climate & Likely noise-induced / non-bifurcation & AR(1), variance & Dansgaard-Oeschger events; Noise-induced transitions; non-CSD dynamics & No robust pre-transition trends in AR(1)/variance. \\
\cite{gsell2016evaluating}     $\bullet$        & Freshwater ecosystem & Mixed / real-world regime shifts & AR(1), SD & Complex drivers; ecosystem variability & EWS not reliable or consistent across systems. \\
\cite{o2021early}              $\bullet$        & Epidemics (COVID-19) & Wave-specific, policy/behaviour-driven dynamics & AR(1), variance, RR & Changes in interventions, behaviour, transmission & EWS performance depends strongly on evolving dynamics. \\
\cite{rohde2022applying}       $\bullet$        & Freshwater ecosystem & Bifurcation uncertain; multi-driver change & AR(1), SD, skewness, kurtosis & Multiple simultaneous drivers; nonlinearities & Indicators disagree; interpretation is fragile. \\
\cite{o2023early}              $\bullet$        & Freshwater ecosystem & Mixed; non-bifurcation and noisy transitions & Generic indicators and combinations & Multiple stressors; taxon-specific responses; noise & Real lake shifts often evade generic EWS. \\
\cite{dai2015relation}  $\blacktriangle\!\bullet$ & Budding yeast & Bifurcation-induced tipping & CV, autocorrelation time, RR & Anticorrelation of resilience vs. stability; multi-driver effects & With two drivers changing together, simulations showed that faster recovery can mask declining resilience. \\
\cite{rietkerk2025ambiguity}   $\blacktriangle\!\bullet$ & Generic or mixed & CSD not unique to fold tipping; nonstationarity issues & AR(1), variance, RR & Smooth reversible changes; data nonstationarity; recording effects & CSD-like patterns are not diagnostic; high risk of misreads. \\
\bottomrule
\end{tabular}
\end{sidewaystable}

\subsection{Machine learning and data-driven approaches} Limitations of classic EWS motivate different approaches to prediction. Machine learning (ML) and deep learning (DL; e.g., neural networks) are increasingly used to detect critical transitions because of their strong performance in time-series classification. Many abrupt shifts are preceded by diagnostic patterns (ranging from classical CSD signatures to more subtle, less well-understood precursors) that can be leveraged for anticipation. This naturally aligns with the strengths of ML and DL, since deep learning is widely regarded as state-of-the-art for pattern recognition~\cite{lecun2015deep}.

Recent work shows that DL architectures, particularly those employing convolutional layers, can outperform traditional statistical metrics for tipping-point detection~\cite{bury2021deep, deb2022machine, liu2026tipping}. These advantages appear even more pronounced when tipping is driven by non-classical mechanisms, such as R-tipping~\cite{huang2024deep}. These results promote hybrid strategies that integrate ML with conventional EWS, potentially combining the interpretability and mechanistic grounding of statistical indicators with the flexibility and predictive power of data-driven models. However, the reliability of deep-learning predictions can depend on which dynamics are represented in the training data and how the observed time series are preprocessed~\cite{bury2021deep, dablander2022deep, lapeyrolerie2021teaching}.

\section{Selected applications}
\label{sec:apps}
In the following case studies, we prioritize simple models that capture the essential dynamics of each system. 

\subsection{Lake eutrophication}
\begin{figure}[ht] \centering \includegraphics[width=0.6\textwidth]{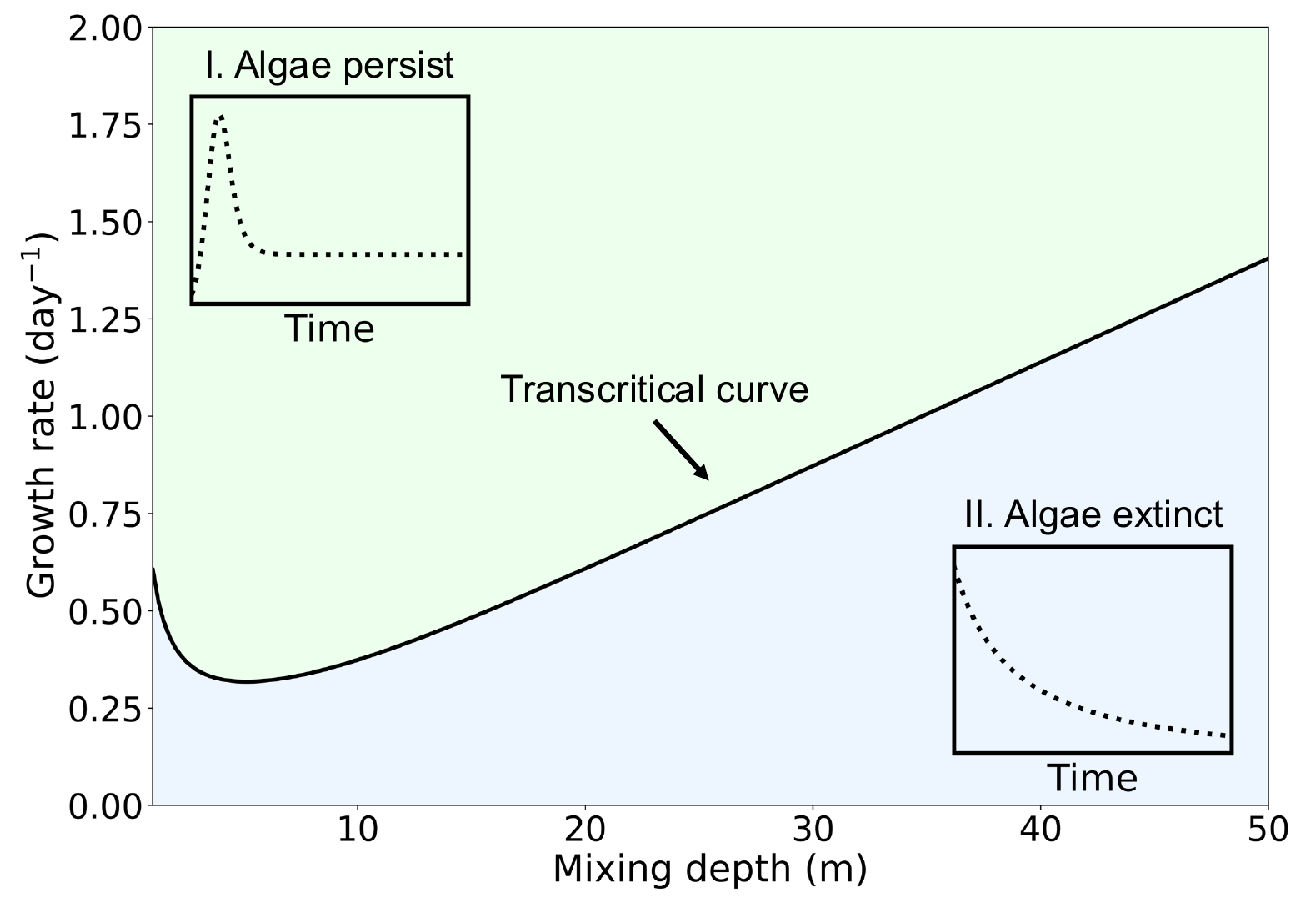} \label{lake_bifurcation} \caption{Two-parameter bifurcation diagram of the stoichiometric algae model showing the effects of growth rate (r) and epilimnion depth ($z_m$) on algal population stability. Regions are labeled and colored for algal persistence and extinction. Within each region, there is an example time series showing how the population of algae behaves given the stability.} \end{figure}

Temperate and subtropical lakes often sit near a threshold between two contrasting regimes: a clear, oxygenated state with diverse biota and strong macrophyte feedbacks, and a turbid, algae-dominated state characterized by elevated nutrient levels and recurrent phytoplankton blooms \cite{Scheffer1993,Carpenter2005,scheffer2009early}. In the clear-water regime, submerged vegetation and zooplankton grazing balance phytoplankton populations. Light penetrates deeper, benthic processes remain aerobic, and internal phosphorus release from sediments is limited. In the turbid regime, dense phytoplankton growth attenuates light and kills macrophytes, while post-bloom decomposition depletes oxygen and releases phosphorus from sediments. This positive feedback loop stabilizes the eutrophic state and creates hysteresis upon attempted recovery (Figure \ref{lake_bifurcation}) \cite{Carpenter2005,scheffer2009early}. As a result, humans observe surface scums, foul odour events, mass fish death, beach closures, and toxin advisories \cite{Huisman2018}. Lake eutrophication, and by extension harmful algal blooms, involves multiple tipping points that often interact.

B-tipping is a common mechanism for eutrophication. Gradual nutrient enrichment, often compounded by warming, erodes resilience until the clear-water attractor loses stability or disappears. Higher algal concentration reduces light and oxygen availability, enhancing internal phosphorus release and weakening grazing, further boosting algal growth \cite{Scheffer1993,Carpenter2005}. The shift from oligotrophic (clear) to eutrophic (turbid) conditions can be abrupt, and recovery is hysteretic, requiring nutrient reduction below the level that triggered collapse \cite{Carpenter2005,scheffer2009early}. Here, we detail a parsimonious stoichiometric lake epilimnion model that captures the oligotrophic-eutrophic threshold and provides an interpretable analysis \cite{Wang2007}. Let $A$ denote algal carbon biomass, $Q$ the algal intracellular phosphorus-to-carbon ratio, and $P$ the dissolved mineral phosphorus. With depth-averaged light limitation $h(A)$ and Droop uptake for phosphorus, a stoichiometric AQP system is
\begin{align*}
\dot A &= r A\Big(1-\frac{Q_m}{Q}\Big) h(A)-\Big(l+\frac{v+D}{z_m}\Big)A,\\
\dot Q &= \rho(Q,P)- rQ\Big(1-\frac{Q_m}{Q}\Big) h(A),\\
\dot P &= \frac{D}{z_m}\,(P_{\mathrm{in}}-P)-\rho(Q,P)\,A,
\end{align*}
where $h(A)=\frac{1}{z_m}\int_0^{z_m}\frac{I(s,A)}{I(s,A)+H}\,\mathrm ds$, $I(s,A)=I_{\rm in}\exp[-(kA+K_{\rm bg})s]$, and $\rho(Q,P)=\beta(P)(Q_M-Q)$ is the saturating P-uptake function, where
\begin{equation*}
    \beta(P)=\frac{\rho_m}{Q_M-Q_m}\frac{P}{M+P},
\end{equation*}
with $\rho_m$ denoting the maximal specific P-uptake rate and $M$ the half-saturation constant. Additionally, $r$, $Q_m$, $v$, $D$, $z_m$, $P_{\text{in}}$ represent the algal growth rate, cell quota at which growth ceases, algal sinking rate, water exchange rate, epilimnion depth, and input of phosphorus into the system, respectively. This system has an extinction equilibrium $E_0=(0,\widehat Q,P_{\rm in})$ with $\widehat Q=\frac{\beta(P_{\rm in})Q_M+r Q_m h(0)}{\beta(P_{\rm in})+r h(0)}$ and a positive equilibrium $E^\ast=(\bar A,\bar Q,\bar P)$ when a basic algal viability threshold is exceeded. Defining the algal reproductive number
\begin{equation*}
    R_0 = \frac{r h(0)\,\big(1-Q_m/\widehat Q\big)}{\,l +(v+D)/z_m\,}.
\end{equation*}
Under the assumptions of \cite{Wang2007}, $R_0<1$ implies that $E_0$ is globally asymptotically stable (algal extinction); $R_0>1$ implies that $E_0$ is unstable, a unique positive equilibrium $E^\ast$ exists, and algae uniformly persist for $A(0)>0$ (Figure~\ref{lake_bifurcation}).

Biophysically, $R_0$ increases with incident light and phosphorus supply and decreases with dilution/export: a compact threshold linking management levers (nutrient loading, mixing depth) to state \cite{Wang2007}. On longer management horizons, additional sediment feedbacks and macrophyte loss can turn this threshold into a classical fold with hysteresis \cite{scheffer2009early}. Figure \ref{lake_bifurcation} shows a two-parameter transcritical bifurcation for algae as a function of epilimnion depth ($z_m$) and growth rate ($r$). In bistable lake models, even when the clear-water equilibrium remains linearly stable at a given parameter value, a sufficiently rapid change in a driver (a heatwave, an abrupt nutrient pulse, or a rapid shift in $z_m$) can eject trajectories from the basin of attraction. For a class of bistable ecological networks, Panahi et al.~\cite{panahi2023} derived a scaling law for the probability of R-tipping under parameter drift at rate $u$ over a finite interval $[\theta_{\min},\theta_{\max}]$:
\begin{equation*}
    \Phi(u)\approx B\exp \Big[-C(\theta_{\max}-\theta_{\min})/u\Big].
\end{equation*}
Here, $B,C>0$ are model-dependent constants. In their two-dimensional reduced model, $C$ is the maximum possible unstable eigenvalue of the mediating unstable fixed point on the boundary separating the basins of the survival and extinction attractors when the parameter $\theta$ varies in the range $[\theta_{\min},\theta_{\max}]$. In practice, lakes exposed to rapid meteorological or watershed shocks may thus tip even if their quasi-static resilience appears adequate. Additionally, extreme storms, wildfire ash deposition, or invasive grazers can trigger N-tipping by knocking the system over a basin boundary. Empirically, proximity to such boundaries can appear as \emph{flickering}: alternating clear/turbid years as random shocks toggle the state between shallow basins before a permanent shift \cite{Veraart2012,Dakos2019}. Global remote-sensing analyses of lake productivity report that candidate regime shifts are detectable but not ubiquitous, with their occurrence increasing over recent decades and strongly modulated by human pressure in catchments; thus, stochasticity and exogenous variability are integral to the risk landscape \cite{Gilarranz2022}.

Equilibria organize the autonomous AQP system. P-tipping can occur once one accounts for the fact that many lakes are seasonally forced. For example, water temperature, epilimnion depth, and nutrient loading/export vary on an annual cycle, and the relevant baseline state is often a stable seasonal orbit rather than a steady equilibrium. Stoichiometric models with explicit seasonal forcing in light or nutrient supply exhibit recurrent bloom cycles and threshold behaviour under environmental variability \cite{Zhao2020,Huppert2005}. Seasonal mixing, in particular, can shift both the magnitude and timing of the annual bloom, and its sensitivity to mixed-layer depth and resource supply \cite{Peeters2013}. Here, a finite-time perturbation such as a storm, a short nutrient pulse, or a brief heatwave can induce a large excursion only for certain phases of the seasonal orbit, for example, when the system is already near a low-reserve part of the cycle. Such excursions constitute phase-induced tipping if they lead to capture by an alternative attractor while trajectories starting from other phases return to the original regime \cite{alkhayuon2021phase}.

Classical early warning signals grounded in critical slowing down can flag resilience loss in some lakes \cite{Gilarranz2022}. However, performance varies widely when nonstationarity, intense noise, or rate effects dominate \cite{gsell2016evaluating,o2023early}. In practice, combining mechanistic models, multiple indicators, and tracking exogenous drivers yields more reliable tipping risk assessment than any single statistic \cite{Wang2012,scheffer2009early,SerpicoWang2026}.

\subsection{Behavioural plasticity}\label{sub:Plasticity Model}
In contemporary consumer-resource models, the consumer's foraging behaviour is assumed to be constant, with a fixed attack or feeding rate \cite{Rosenzweig1963}. While this captures the essential consumer-resource dynamics, it overlooks the influence of behavioural plasticity, the capacity of individuals to adjust their foraging behaviour in response to environmental conditions such as resource availability, competition, or predation risk. Such behavioural flexibility can significantly alter foraging strategies depending on both consumer and resource densities \cite{Ahmed2024, Jeschke2005, Michael2020}. Moreover, many real ecosystems operate under strongly noisy environmental conditions. For example, analyses of high-frequency data from Lake Mendota show that stochasticity can induce random switching of phycocyanin between high and low states \cite{carpenter2020stochastic}. Similarly, experimental predator–prey studies demonstrate that noise can drive reversible transitions between coherent and incoherent oscillations \cite{blasius2020long}. 

To capture adaptive foraging under fluctuating environmental conditions and resource availability, we consider the following stochastically forced consumer–resource model in which the attack rate is treated as a dynamic variable rather than a fixed parameter. The corresponding deterministic model was studied in Ahmed et al. \cite{ahmed2025}. Let $x_t$ and $y_t$ denote the resource and consumer densities, respectively. Then
\begin{align}\label{model1}
\begin{cases}
dx_t =
\left[
rx_t\left(1-\dfrac{x_t}{k}\right)
-\dfrac{\beta(x_t,y_t)x_ty_t}
{1+\beta(x_t,y_t)hx_t}
\right]dt+\sigma_1x_tdB_{1,t},\\[1.5em]
dy_t =
\left[
e\dfrac{\beta(x_t,y_t)x_ty_t}
{1+\beta(x_t,y_t)hx_t}
-my_t
\right]dt+\sigma_2y_tdB_{2,t}.
\end{cases}
\end{align}
where $r$ is the intrinsic per capita growth rate of the resource, $k$ is the environmental carrying capacity, $m$ denotes the per capita mortality rate of the consumer, and $e$ is the conversion efficiency by which consumed resources are transformed into new consumer biomass. $B_1(t)$ and $B_2(t)$ are independent standard Wiener processes whose formal derivatives are Gaussian white noise processes, and positive constants $\sigma_1$ and $\sigma_2$ denote the noise intensities. For simplicity, we assume $\sigma_1=\sigma_2=\sigma$. Traditionally, the attack rate $\beta$ (also called the foraging rate) is modelled as a constant. To incorporate behavioural plasticity in consumer foraging, $\beta$ depends on both resource and consumer densities, $\beta(x,y)$, as in \cite{ahmed2025}.
\begin{align}\label{beta}
\beta(x,y)=b_0+\dfrac{a y}{cx+y},
\quad x,y\geq0,\quad x+y>0.
\end{align}
Here $b_0$ is the minimum (baseline) attack rate associated with extreme shyness, $a$ is the maximum possible increase in attack rate corresponding to extreme aggressiveness, and $c$ is a half-saturation constant controlling the strength of behavioural response. This formulation satisfies $b_0 \le \beta(x,y) \le b_0+a$, is increasing in consumer density $y$ and decreasing in resource density $x$, and reduces to the baseline rate $b_0$ when resources are abundant relative to consumers. Food scarcity promotes increased aggressiveness, while high consumer density leads to saturation due to competitive costs.

\begin{figure}[ht]
    \centering
    \includegraphics[width=\linewidth]{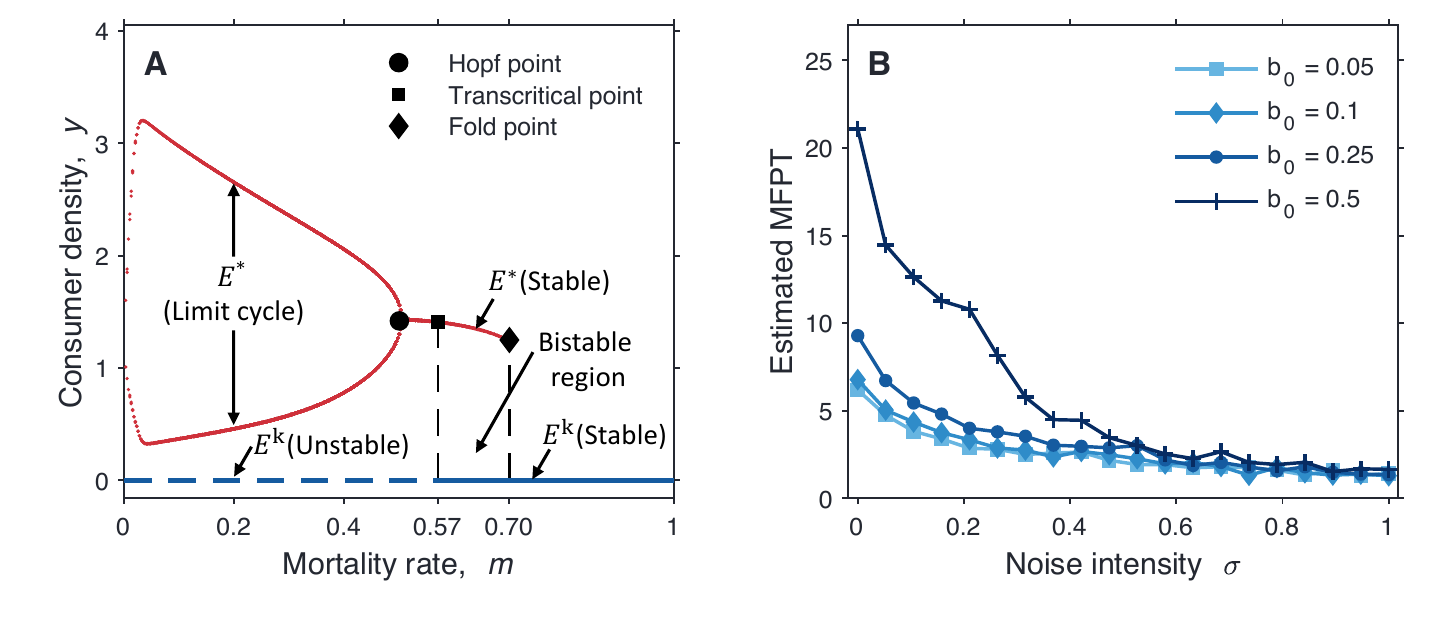}
    \caption{Consumer dynamics for the model \eqref{model1} under (A) Bifurcation structure with respect to the mortality rate $m$ without noise, and (B) Estimated mean first passage time (MFPT) as a function of noise intensity for different baseline attack rates $b_0$.}
    \label{fig:bifurm}
\end{figure}

In the deterministic case of the model \eqref{model1} ($\sigma=0$), gradual changes in a control parameter can progressively erode system resilience as a tipping point is approached. For example, anthropogenic stressors, including harvesting, chemical pollutants, microplastics, and acoustic emissions, increase consumer mortality ($m$) and can drive the ecosystem toward degradation and abrupt regime shifts. To assess this effect, we vary the mortality rate $m$ while keeping all other parameters fixed; remaining parameter values are taken from \cite{ahmed2025}. As shown in Figure~\ref{fig:bifurm}A, the mortality rate ($m$) increases, the system undergoes a sequence of bifurcations that lead to bifurcation-induced tipping (B-tipping). For a low mortality rate $m$, the interior equilibrium ($E^*$) is unstable, and the dynamics are governed by a stable limit cycle, corresponding to persistent consumer-resource oscillations. At the Hopf point, oscillations vanish, and trajectories approach an interior equilibrium. A subsequent transcritical bifurcation stabilizes the resource-only equilibrium ($E^k$), and together with a saddle-node bifurcation creates a bistable region where two stable equilibria ($E^*$ and $E^k$) coexist. Within this region, perturbations that drive the system across the basin boundary can cause an abrupt shift in consumer density. At the fold point, one stable equilibrium disappears entirely, forcing a sudden transition to the remaining attractor, which is the hallmark of B-tipping.

Although deterministic models can capture key features of population dynamics, consumer–resource systems are inherently variable due to external environmental fluctuations \cite{higgins1997stochastic}. In multistable regimes, for example, the bistable region shown in Figure~\ref{fig:bifurm}A, stochastic perturbations can induce transitions between coexisting attractors. Figure~\ref{fig:bifurm}B illustrates noise-induced consumer collapse by examining the mean first passage time (MFPT, see Appendix~\ref{MFPT}) to a quasi-extinction threshold under varying noise intensities and different baseline attack rates $b_0$. At low noise levels, larger $b_0$ yields longer MFPTs, reflecting greater resilience, but these differences diminish as noise increases and the collapse threshold is reached more rapidly across all cases. This highlights how stochastic variability can increase the risk of consumer collapse even when the deterministic coexistence equilibrium remains stable.

In contrast to \cite{alkhayuon2021phase}, which focused on transitions from limit cycles to equilibrium states, here we focus on shifts between alternative equilibria for model \eqref{model1}. However, transitions from stationary states to periodic oscillations are common in population dynamics. In natural systems, multiple tipping mechanisms may operate simultaneously, with one often playing a dominant role \cite{boettiger2020bifurcation}. Investigating the combined effects of interacting tipping mechanisms, therefore, constitutes an important direction for future research \cite{o2020tipping}.

\subsection{Reed musical instruments}
\label{subsec:reed_instruments}
\begin{figure}[htbp]
    \centering
    \includegraphics[width=\textwidth]{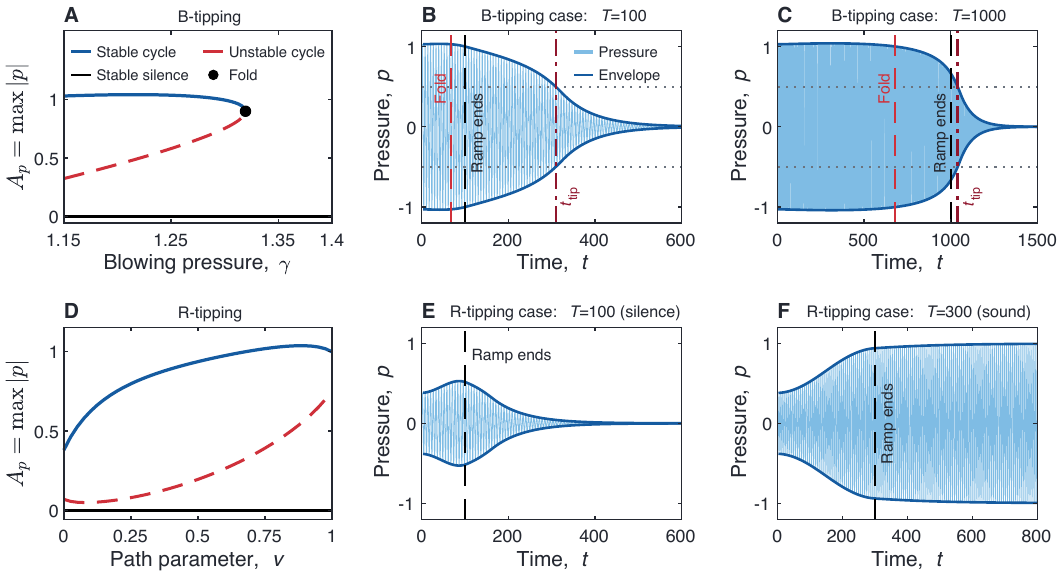}
    \caption{B-tipping (top row) and R-tipping (bottom row) in a reed musical instrument.
    (A) Bifurcation diagram with respect to the blowing pressure $\gamma$ for $\zeta=0.1$.
    (B,C) Delayed B-tipping for transition durations $T=100$ and $T=1000$, respectively.
    (D) Bifurcation diagram for the joint control path given by Eq.~\eqref{eq:reed_R_path}.
    (E,F) Rate-dependent transitions leading to silence ($T=100$) and sustained oscillations ($T=300$). In (a,d), blue solid and red dashed curves denote stable and unstable periodic orbits, respectively, while black solid lines denote the stable silent equilibrium. In (b,c), the vertical lines indicate the fold crossing, the end of the ramp, and the operational tipping time $t_{\mathrm{tip}}$, defined by an amplitude threshold of $0.5$.}
    \label{fig:reed_BR_tipping}
\end{figure}

Reed musical instruments, such as clarinets, provide a physical example of tipping between stationary and oscillatory states. Sound is generated through the interaction among airflow, the vibrating reed, and the instrument's acoustic response. Depending on the blowing pressure and reed opening, silence and sustained oscillations may coexist \cite{Bergeot2014,Terrien2025}. Following the single-mode impedance formulation of Terrien et al.~\cite{Terrien2023}, we write the dimensionless pressure dynamics as
\begin{align*}
    \dot{p} = w, \quad
    \dot{w} &= -p-\dfrac{w}{Q_1}
    +\dfrac{Z_1}{Q_1}\dfrac{\mathrm{d}u}{\mathrm{d}t}, \quad 
    u = F(p,\gamma,\zeta),
\end{align*}
where
\begin{equation*}
    F(p,\gamma,\zeta)
    =\zeta[1-\gamma+p]_+
    \operatorname{sgn}(\gamma-p)\sqrt{|\gamma-p|}.
\end{equation*}
Here, $p$ is the acoustic pressure, $w=\dot{p}$, $u$ is the airflow, $\gamma$ is the blowing pressure, and $\zeta$ represents the effective reed opening. The parameters $Q_1$ and $Z_1$ characterize the acoustic resonator, and $[x]_+=\max\{x,0\}$ accounts for reed closure. When the blowing pressure and reed opening vary in time, the airflow derivative includes their contributions. Wherever $F$ is differentiable,
\begin{equation*}
    \frac{\mathrm{d}u}{\mathrm{d}t}= F_p w + F_\gamma\dot{\gamma} + F_\zeta\dot{\zeta}.
\end{equation*}
For $Q_1=36.6$, $Z_1=50$, and $\zeta=0.1$, the model exhibits bistability between a stable silent equilibrium and a stable periodic orbit, with an unstable periodic orbit separating their basins of attraction. As the blowing pressure increases, the stable and unstable periodic orbits collide and disappear through a fold bifurcation at $\gamma_F\approx1.319$ (Figure~\ref{fig:reed_BR_tipping}A). To illustrate B-tipping, we initialize the system on the stable periodic orbit at $\gamma=1.15$ and increase the blowing pressure according to
\begin{equation*}
    \gamma(t)=1.15+0.25\min\left\{\dfrac{t}{T},1\right\},
    \qquad \zeta=0.1,
    \label{eq:reed_B_path}
\end{equation*}
where $T$ denotes the transition duration. For both rapid ($T=100$) and slow ($T=1000$) parameter variations, the system eventually converges to the silent equilibrium (Figure~\ref{fig:reed_BR_tipping}B,C). The frozen sounding orbit disappears when $\gamma(t)$ crosses $\gamma_F$, but the pressure oscillations decay over a finite time. Figure~\ref{fig:reed_BR_tipping}B,C distinguishes the fold-crossing time from the later time at which the pressure envelope falls below $0.5$. Changing the ramp duration changes the observed transient; both ramps end at $\gamma=1.40$, beyond the fold.

To investigate R-tipping, we allow both the blowing pressure and effective reed opening to vary along the prescribed path
\begin{equation}
\begin{cases}
    \begin{aligned}
        \gamma(v)&=1.01+0.29v^2,\\
        \zeta(v)&=0.05+0.05(2v-v^2),
    \end{aligned}
    \qquad
    v(t)=\min\left\{\dfrac{t}{T},1\right\}.
\end{cases}
    \label{eq:reed_R_path}
\end{equation}
Along the joint control path, the frozen computations show stable and unstable periodic orbits at every sampled parameter setting (Figure~\ref{fig:reed_BR_tipping}D). We start both ramps at the same point on the initial sounding orbit and traverse the same path from $(\gamma,\zeta)=(1.01,0.05)$ to $(1.30,0.10)$. After the controls reach their final values, the fast ramp ($T=100$) leaves the trajectory in the basin of the silent equilibrium, while the slower ramp ($T=300$) leaves it in the basin of the sounding orbit (Figure~\ref{fig:reed_BR_tipping}E,F). The change in outcome with ramp duration provides numerical evidence of rate-induced tipping from a periodic attractor for the initial phase considered~\cite{AlkhayuonAshwin2018}.

\section{Beyond tipping: transient dynamics}
\label{sec:transient}
Abrupt changes in ecological dynamics are often interpreted as tipping events. A transition may be caused by a change in the attracting structure of the system (B-tipping), by stochastic escape from a basin of attraction (N-tipping), or by failure to track a moving attracting state under sufficiently rapid forcing (R-tipping). An equilibrium-entered view, however, provides little insight into the transient behaviour of systems that are not near the equilibrium~\cite{holling1973resilience}. The mechanism underlying an ``abrupt change" may also be a \textit{long transient}: a finite-time trajectory that remains far from its asymptotic behaviour for a period longer than the observational window and then moves rapidly to another part of phase space \cite{hastings2001transient,hastings2004transients,hastings2018transient,morozov2020long}. Long transient could occur even without changes in parameters~\cite{morozov2020long}. Therefore, the practical problem is not simply to detect an abrupt shift, but to distinguish a change in the relevant attracting or basin structure from a delayed finite-time passage through phase space (see open problem 4 in Section~\ref{sec:open_problems}).

Trajectories can spend a long time near sets that are not attracting in the usual asymptotic sense, including low-velocity bottlenecks, saddle-type invariant sets, heteroclinic channels, and chaotic saddles \cite{kuehn2011mathematical,lai2011transient,morozov2020long}. These mechanisms can generate stable-looking time series followed by large excursions even when there is no contemporaneous change in external forcing. Three cases are especially relevant for interpreting apparent tipping events in ecological records: saddle-node ghosts, saddle crawl-bys, and transient chaos~\cite{hastings2018transient}.

The first mechanism is the bottleneck left by a nearby saddle-node bifurcation. At a saddle-node bifurcation, a stable equilibrium and a saddle coalesce and disappear \cite{strogatz2018nonlinear,kuznetsov1998elements}. For a parameter value just beyond the bifurcation, no equilibrium remains, but the vector field can still be very small in the region where the equilibria previously existed. This region is often called a ghost or bottleneck, although it is not an attractor in the asymptotic sense \cite{strogatz2018nonlinear,kuznetsov1998elements,morozov2020long}. For the normal form
\begin{equation}
    \dot{x}=\mu+x^2,\qquad \mu>0,
\end{equation}
the time required to cross a symmetric bottleneck interval $[-L,L]$ is
\begin{equation}
    T_{\mathrm{b}}(L)
    =
    \int_{-L}^{L}\frac{dx}{\mu+x^2}
    =
    \frac{2}{\sqrt{\mu}}
    \arctan\left(\frac{L}{\sqrt{\mu}}\right).
\end{equation}
Thus, when $L/\sqrt{\mu}\gg 1$,
\begin{equation}
    T_{\mathrm{b}}(L)\sim \frac{\pi}{\sqrt{\mu}}.
    \label{eq:ghost_scaling}
\end{equation}
For fixed entrance and exit sections on opposite sides of the former equilibrium, the leading coefficient is independent of their locations. A small positive $\mu$ can therefore generate long deterministic delays even though the former stable state no longer exists. Observations restricted to this interval may appear quasi-stationary or slowly drifting over the available window. However, this apparent stability is a finite-time effect rather than convergence to an attractor. 

A related bottleneck occurs near a saddle-node on an invariant circle. In this case, a saddle and node coalesce on a closed invariant curve, and the period of the resulting oscillatory passage diverges as the bifurcation is approached since trajectories spend increasingly long times near the former saddle-node \cite{strogatz2018nonlinear,kuznetsov1998elements}. This mechanism should be distinguished from a fold of limit cycles, where stable and unstable periodic orbits collide. Both mechanisms can produce long delays; however, they correspond to distinct bifurcations.

The timing problem is more subtle when the control parameter changes in time. For example, in a dynamic fold problem such as $\dot{x}=\mu(t)+x^2$ with slowly varying $\mu(t)$, departure need not occur exactly at the static bifurcation point. Trajectories may persist beyond the static threshold before leaving the bottleneck abruptly \cite{neishtadt2009stability,berglund2006noise,kuehn2011mathematical}. Here, the time spent beyond the fold and the amplitude of the overshoot can obey related scaling laws, including an inverse-square relation between time and amplitude under appropriate asymptotic assumptions \cite{ritchie2019inverse}. More generally, quantifying reaching times in transient dynamics requires care since the observed time to approach or leave a regime depends on the chosen reference set, threshold, and observation window \cite{kittel2017timing}.

The second mechanism is a saddle crawl-by. Here, the trajectory passes near an actual saddle-type equilibrium or invariant set, unlike the ghost of a disappeared equilibrium. A crawl-by occurs when the trajectory approaches the saddle along stable directions, narrowly misses it, and then exits along unstable directions \cite{hastings2004transients,hastings2018transient,morozov2020long}. Let $x_s$ be a hyperbolic saddle equilibrium and let $ W^S (x_s)$ denote its stable manifold. Assuming that the unstable part of the linearization is diagonalizable with real eigenvalues, the linearized unstable components satisfy
\begin{equation}
    \dot{z}_j=\mu_jz_j,\quad \mu_j>0,
\end{equation} where the $\mu_j$ are the positive unstable eigenvalues. If the exit section is defined by $|z_j|=\rho_j$, then the local residence time is approximately
\begin{equation}
    T_{\mathrm{crawl}}
    \approx
    \min_{\mu_j>0}
    \frac{1}{\mu_j}
    \log\left(\frac{\rho_j}{|z_j(0)|}\right).
    \label{eq:crawl_general}
\end{equation}
A term with $z_j(0)=0$ is interpreted as $+\infty$. In the simplest case with one unstable direction, this reduces to
\begin{equation}
    T_{\mathrm{crawl}}
    \approx
    \frac{1}{\mu_u}
    \log\left(\frac{\rho}{\delta}\right),
    \label{eq:crawl_simple}
\end{equation}
where $\delta=|z(0)|$ is the entry distance from the stable manifold in the unstable coordinate. Thus, the delay grows logarithmically as the trajectory approaches $ W^S (x_s)$. The invariant-manifold geometry is standard, but the passage-time estimate follows directly from the local linearization near the saddle \cite{wiggins2003introduction,guckenheimer2013nonlinear}.

Crawl-bys can be amplified when several saddle neighbourhoods are connected by invariant manifolds, forming heteroclinic channels or networks. In such systems, trajectories may move through a structured sequence of metastable-looking states, with residence times controlled by entry distances and eigenvalue ratios near successive saddles \cite{krupa1995asymptotic,krupa1997robust,ashwin1999heteroclinic}. A similar saddle-mediated switching occurs in high-dimensional network models, where saddle-type structures act as gateways between transient states \cite{rabinovich2008transient}. The resulting time series can resemble repeated regime shifts even though the dynamics are organized by non-attracting invariant sets rather than by repeated loss of stability of equilibria.

The third mechanism is transient chaos. In this case, trajectories can shadow a chaotic saddle for a long time before escaping to another region of the phase space \cite{lai2011transient,tel2008chaotic,altmann2013leaking}. The escape-time distribution is then determined by the geometry of the chaotic saddle and the leak through which trajectories leave it. This can be mistaken for stochastic switching or noise-induced tipping if only a short finite record is available, especially when the eventual escape is abrupt relative to the preceding residence time.

These distinctions matter since commonly used predictive tools, including standard EWS, are built around a particular mechanism. Classical indicators such as increasing variance and autocorrelation are motivated by CSD \cite{kuehn2011mathematical,dakos2012methods,lade2012generalized}. In a ghost, the attracting equilibrium has already disappeared; the slow motion is governed by the small magnitude of the vector field in the bottleneck. In a crawl-by, the trajectory is not fluctuating around an attractor at all; it is passing near a saddle-type object. In transient chaos, the relevant structure is a non-attracting chaotic saddle. Therefore, a monotone increase in local variance or autocorrelation need not precede the observed shift, and the failure of EWS should not, by itself, be interpreted as evidence against deterministic structure \cite{boettiger2012early,boerlijst2013catastrophic}.

Distinguishing tipping from long transients is therefore an identification problem. If a collapse occurs without an obvious contemporaneous driver change, one should verify whether the relevant driver changed earlier on a timescale comparable to the inferred transient delay. This is especially important for ghost dynamics and dynamic bifurcations, where the driver may cross a threshold long before the observed departure. The operational consequence is that an abrupt shift in a finite record does not, by itself, identify a tipping mechanism. Long transients imply that prediction can be ill-posed unless the observational window spans the relevant slow timescale. The appropriate response is to place the system in a mechanistic class, test whether an attracting set exists in the relevant parameter regime, and, whenever possible, use replication or mechanistic ensembles to separate deterministic delay, stochastic escape, and bifurcation-induced loss of stability.

\section{Open problems and future directions}
\label{sec:open_problems}

Research on critical transitions has expanded rapidly (Figure~\ref{fig:Accumulated_Publications_Tipping_Mechanism}A), yet a significant gap remains between our mathematical understanding of tipping in low-dimensional models and the ability to anticipate transitions in complex systems. The common mathematical framework developed in Section~\ref{sec:general_formulation} clarifies the distinctions among the five mechanisms synthesized in this work (B-, R-, N-, P-, and F-tipping). In practice, a single observed trajectory may be consistent with more than one mechanism. We highlight seven open problems (in abbreviation, OP) that illustrate the analytical, statistical, and computational challenges of moving from retrospective classification to quantitative prediction and control.

\subsection*{OP1: The inverse problem of mechanism identification}
The \textit{forward problem} of deriving dynamical signatures from a specified tipping mechanism has received considerable attention. The corresponding \textit{inverse problem} is to infer, from finite, noisy, and nonstationary data, which mechanism, or combination of mechanisms, gave rise to an observed transition. Distinct dynamical mechanisms can generate overlapping statistical signatures in finite records~\cite{dakos2024tipping}. For example, slow passage near a saddle or through a bottleneck can be mistaken for CSD near a local bifurcation (B-tipping). Developing rigorous identifiability criteria is therefore a central challenge. Such criteria should aim to clarify when hypothesis tests and methods from geometric or topological data analysis can distinguish mechanisms from observations alone and when additional information about the forcing is needed.

\subsection*{OP2: High-dimensional and spatiotemporal tipping}
Many rigorous tipping results have been established for low-dimensional ordinary differential equations, whereas real physical, ecological, and engineered systems are typically high-dimensional, spatially extended, or networked. For systems described by partial differential equations (PDEs) or coupled dynamical networks, how can destabilizing spatial or collective modes be detected when their structure is unknown a priori? In spatially extended media, transitions may not unfold as uniform global collapses; instead, they frequently initiate via localized nucleation, front propagation, or pattern breakdown that univariate EWS fail to capture. An important step in developing multivariate and operator-based early warning signals is to determine which variables to monitor and at what spatial and temporal resolution.

\subsection*{OP3: Global stability, basin geometry, and quasipotential estimation}
Classical stability theory emphasizes local linearization and asymptotic attractors, yet many abrupt transitions are governed by global phase-space geometry rather than local eigenvalue crossings~\cite{kuznetsov1998elements}. Early warning theory for global bifurcations, such as homoclinic tangencies, heteroclinic connections, and boundary crises, remains comparatively undeveloped. A state may remain strongly linearly stable while its basin of attraction erodes, leaving the system highly vulnerable to finite perturbations or weak noise. A key mathematical and computational goal is to develop tractable methods for approximating basin boundaries, escape barriers, and quasipotentials in non-gradient systems from models and time-series data.  For N-tipping, a further question is when estimates of the probability of basin escape can reliably predict sustained transitions to a specified alternative attractor.

\subsection*{OP4: Finite-time inference under long transients}
\label{OP4}
As emphasized in Section~\ref{sec:transient} and in recent ecological theory~\cite{morozov2020long}, complex systems can linger over operationally long timescales near slow dynamical bottlenecks or non-attracting invariant sets. Examples include saddle-node ghosts, saddle crawl-bys, and chaotic saddles. Over finite observational windows, the resulting time series can be difficult to distinguish from fluctuations about an attractor. This transient behaviour complicates both causal attribution and forecasting, because a system that appears stationary may have already crossed a bifurcation threshold. Establishing quantitative, finite-time diagnostics that separate true attractors from slow transient bottlenecks and metastable regimes (and characterizing the minimum observation horizons required for reliable inference) remains an open theoretical problem.

\subsection*{OP5: Safe corridors, optimal control, and multiparameter paths}
In nonautonomous systems, tipping depends not only on parameter values but also on the geometry and speed of the parameter path. Near codimension-two organizing centers (such as Bogdanov-Takens points), bifurcation sets are intricately folded, so different trajectories through parameter space can intersect instability boundaries in distinct sequences and produce qualitatively different transitions~\cite{kuznetsov1998elements}. For R-tipping, general global criteria characterizing the basin boundaries (or edge states) that separate tracking from tipping remain elusive outside low-dimensional or slow-fast settings. Formulating a control-theoretic framework for \textit{tipping avoidance} (computing optimal \textit{safe corridors} and rate bounds in multi-parameter space that steer a system without triggering R-tipping or crossing hazardous bifurcation manifolds) offers a fertile intersection between nonautonomous dynamics and optimal control.

\subsection*{OP6: Physics-informed machine learning and uncertainty quantification}
Recent studies show that deep learning architectures can outperform classical EWS on benchmark transition detection tasks~\cite{bury2021deep}. However, purely data-driven models often lack interpretability, struggle under distribution shift across bifurcation classes, and face fundamental trade-offs between sensitivity and false-alarm rates~\cite{boettiger2012quantifying}. A promising mathematical direction is designing structure-preserving, physics-informed learning frameworks that integrate dynamical constraints, such as normal-form geometry or Freidlin-Wentzell large deviation theory~\cite{yu2024learning}, directly into neural or operator-learning architectures. Achieving rigorous, calibrated uncertainty quantification for predicted tipping probabilities and lead times in nonstationary, high-dimensional regimes remains essential for high-stakes decision making.

\subsection*{OP7: Multi-driver interactions and tipping cascades}
Real-world systems are rarely subject to a single driver. Slow drift (driving B-tipping), random fluctuations (driving N-tipping), rapid pulses (driving R-tipping), and periodic or multi-frequency forcing (driving P- and F-tipping) can act concurrently across coupled subsystems. The same driver may also contribute to multiple mechanisms. For example, the effect of a periodic disturbance may depend both on its frequency and on the phase of the system when the disturbance begins. A central challenge is to determine the conditions under which interacting drivers amplify instability and those under which competing forcing or specific frequency combinations stabilize a system. In coupled systems, a key question is how to distinguish a tipping cascade, in which a transition in one component promotes tipping in another, from successive responses to a common external driver~\cite{wunderling2024climate}.

\medskip
Addressing these seven problems will require sustained collaboration across dynamical systems, stochastic analysis, scientific computing, control theory, and data science. By grounding statistical diagnostics and machine learning methods in the underlying geometry of attractors, basins of attraction, forcing timescales, and non-attracting invariant sets, applied mathematics can provide a rigorous foundation for anticipating, interpreting, and ultimately mitigating critical transitions.

\bigskip
\appendix

\section{Normal forms}
\label{Normal Forms}

\subsection*{Hopf bifurcation}
We consider the following planar system to investigate the Hopf bifurcation: 
\begin{equation}
\begin{aligned}
    \dot{x} &= \mu x - y + s x\,(x^{2} + y^{2}), \\
    \dot{y} &= x + \mu y + s y\,(x^{2} + y^{2}),
\end{aligned}
\label{eq:hopf-normal-form}
\end{equation}
which has a single equilibrium at the origin. The Jacobian at \((0,0)\) has eigenvalues  
\[
\nu_{1,2} = \mu \pm i,
\]
so the equilibrium is stable for \(\mu < 0\) and unstable for \(\mu > 0\).

Two cases arise depending on the sign of \(s\):
\begin{enumerate}
    \item \textbf{Supercritical Hopf bifurcation} (\(s = -1\)):  
    A stable limit cycle is created for \(\mu > 0\), emerging smoothly from the equilibrium as it loses stability.

    \item \textbf{Subcritical Hopf bifurcation} (\(s = +1\)):  
    An unstable limit cycle exists for \(\mu < 0\), collapsing into the equilibrium at \(\mu = 0\). This configuration is associated with abrupt escapes or large-amplitude excursions after the bifurcation.
\end{enumerate}

\subsection*{Homoclinic bifurcation}
To study the homoclinic bifurcation, we consider the following system:
\[
\dot x = y, \qquad
\dot y = \mu\,y + x - x^{2} + x\,y,
\]
where \(\mu\) is the bifurcation parameter. 

\subsection*{Cusp bifurcation}
Consider the following system for a cusp bifurcation
\begin{equation}\label{eq:cusp-bifurcation}
    \dot{x} = h + r x - x^{3},
\end{equation}

\section{MFPT for consumer collapse}\label{MFPT}
We define consumer collapse as the event that the consumer density falls below a prescribed threshold $y_c>0$, and introduce the collapse set
\begin{equation}
\mathcal{C} := \{(x,y): y \le y_c\}.
\end{equation}

The first passage time to consumer collapse, starting from $(x_0,y_0)=(x,y)$, is given by
\begin{equation}
\tau_c := \inf\{t\geq0 : Y_t \le y_c\}.
\end{equation}

The corresponding mean first passage time (MFPT) is defined as
\begin{equation}
\label{eq:MFPT_consumer}
T_c(x,y) := \mathbb{E}_{(x,y)}[\tau_c],
\end{equation}
which represents the expected time until consumer collapse under stochastic environmental perturbations.

\section{Representative EWS}
\label{app:EWS}
In Table \ref{tab:ews_indicators}, we list representative, though not exhaustive, EWS that can be applied to temporal or spatiotemporal datasets.
\begin{table}
\caption{Representative temporal and spatial early warning signals.}
\label{tab:ews_indicators}
\centering
\small
\begin{tabular}{lp{4.2cm}ccc}
\toprule
\textbf{Indicator} & \textbf{Formula / Description} & \textbf{Trend} & \textbf{CSD-based} & \textbf{Ref.} \\
\midrule
\multicolumn{5}{l}{\textbf{Temporal early warning signals}} \\
\hspace{1em}\\
Standard Deviation & $\sigma = \sqrt{\frac{\sum_{i=1}^N (x_i - \bar{x})^2}{N-1}}$ & $\uparrow$ & \checkmark & \cite{carpenter2006rising} \\
\hspace{1em}\\
CV & $CV = \frac{\sigma}{\bar{x}} \times 100\%$ & $\uparrow$ & \checkmark & \cite{carpenter2006rising}\\
\hspace{1em}\\
Lag-1 Autocorrelation & $AR(1) = \frac{\sum_{i=1}^N \left(\frac{x_i - \bar{x}}{\sigma_x}\right)\left(\frac{y_i - \bar{y}}{\sigma_y}\right)}{N-1}$ & $\uparrow$ & \checkmark & \cite{held2004detection} \\
\hspace{1em}\\
Skewness & $S = \frac{\sum_{i=1}^N (x_i - \bar{x})^3}{N\sigma(X)^3}$ & $\uparrow/\downarrow$ & $\times$ &  \cite{guttal2008changing} \\
\hspace{1em}\\
Kurtosis & $K = \frac{\frac{1}{N}\sum_{i=1}^N (x_i - \bar{x})^4}{\left(\frac{1}{N}\sum_{i=1}^N (x_i - \bar{x})^2\right)^2}$ & $\uparrow$ & $\times$ & \cite{biggs2009turning} \\
\hspace{1em}\\
Spectral Reddening & $S(f) \propto f^{-\beta}$, slope $\beta$ & $\uparrow$ & \checkmark & \cite{dakos2008slowing} \\
\hspace{1em}\\
Flickering & Increased bimodality, state switching & $\uparrow$ & $\times$ & \cite{dakos2012methods} \\
\midrule
\multicolumn{5}{l}{\textbf{Spatial early warning signals}} \\
\hspace{1em}\\
Entropy & $H = -\sum p_i \ln(p_i)$ & $\uparrow/\downarrow$ & $\times$ & \cite{tirabassi2023entropy} \\
\hspace{1em}\\
Spatial Variance & Spatial fluctuations across replicates & $\uparrow$ & \checkmark & \cite{guttal2009spatial} \\
\hspace{1em}\\
Spatial Correlation & Moran's $I$ & $\uparrow$ & \checkmark & \cite{dakos2010spatial} \\
\hspace{1em}\\
Patch Skewness & Distribution asymmetry of spatial patches & $\uparrow/\downarrow$ & $\times$ & \cite{kefi2014early} \\
\hspace{1em}\\
Fisher Information & $I = \int \frac{1}{p(x)} \left( \frac{dp(x)}{dx} \right)^2 dx$ & $\downarrow$ & $\times$ & \cite{sundstrom2017detecting} \\
\bottomrule
\end{tabular}
\end{table}

\section*{Acknowledgments}
H.W.'s research was partially supported by the Natural Sciences and Engineering Research Council of Canada (Individual Discovery Grant RGPIN-2025-05734) and a Canada Research Chair. T.F.'s research was partially supported by the National Natural Science Foundation of China (Grant No. 12671610).

\paragraph*{Use of generative AI}
During the preparation of this manuscript, the authors used AI to assist with editing prose for clarity and style, checking LaTeX formatting, and literature search. The authors assume responsibility for all content.

\paragraph*{Data availability}
No new empirical datasets were generated or analyzed in this study.

\paragraph*{Competing interests}
The authors declare no competing interests.

\bibliographystyle{siamplain}
\bibliography{ref}
\end{document}